\documentclass[a4paper,11pt]{article}
\usepackage[T1]{fontenc}
\usepackage{kpfonts, comment, amsfonts, amsmath, amssymb, amsthm, thmtools, mathtools, geometry, setspace, enumitem}

\usepackage[svgnames,dvipsnames]{xcolor}
\definecolor{theme}{RGB}{170, 0, 0}

\usepackage[unicode=true]{hyperref}
\hypersetup{
colorlinks=true, 
linkcolor=DarkGreen, 
filecolor=black,
citecolor=DarkGreen, 
urlcolor=DarkBlue,
pdftitle={Far-apart Erdős–Pósa property of tree minors}, 
pdfauthor={Kaul}
}

\usepackage[nameinlink,capitalise]{cleveref}

\usepackage[all]{hypcap}

\usepackage[longnamesfirst,numbers,sort&compress]{natbib}
\makeatletter
\def\NAT@spacechar{~}
\makeatother

\usepackage{tikz}
\usetikzlibrary{arrows.meta, backgrounds, calc, decorations.pathreplacing, positioning}
\definecolor{figblue}{RGB}{40, 115, 185}
\colorlet{figgrey}{black!55}
\tikzset{
    every picture/.style = {
        font=\small, line width=0.6pt, line cap=round, line join=round,
        >={Stealth[length=4.5pt, width=4pt]}
    },
    vertex/.style = {circle, inner sep=0pt, minimum size=4pt, fill=#1},
    vertex/.default = black,
    highlight/.style = {draw=#1, line width=1.3pt},
    highlight/.default = theme,
    region/.style = {draw=#1, fill=#1!12},
    region/.default = figgrey,
    ball/.style = {draw=#1, fill=#1!5, line cap=butt, dash pattern=on 3pt off 2pt},
    ball/.default = figgrey,
    faint/.style = {transparency group, opacity=0.45, every path/.style={line width=0.5pt}, mark=*, mark size=1.2pt},
    layer line/.style = {draw=figgrey, line width=0.4pt, line cap=butt, dash pattern=on 3pt off 2pt},
    measure/.style = {<->, draw=black, line width=0.4pt},
    measure brace/.style = {draw=black, line width=0.4pt, decorate, decoration={brace, amplitude=4pt}},
    note/.style = {font=\footnotesize}
}

\allowdisplaybreaks
\setlist{nolistsep}

\DeclareMathOperator{\wow}{wow}
\DeclareMathOperator{\nwow}{nwow}
\DeclareMathOperator{\ord}{ord}

\DeclareMathOperator{\len}{len}
\DeclareMathOperator{\dist}{dist}
\DeclareMathOperator{\full}{full}

\let\tiny\relax
\DeclareMathOperator{\tiny}{tiny}

\let\bot\relax
\DeclareMathOperator{\bot}{bot}

\DeclareMathOperator{\lift}{lift}

\renewcommand{\leq}{\leqslant}
\renewcommand{\geq}{\geqslant}
\renewcommand{\emptyset}{\varnothing}
\DeclarePairedDelimiter\ceil{\lceil}{\rceil}

\DeclarePairedDelimiter\set{\{}{\}}

\usepackage[mathscr]{euscript}

\newtheorem{theorem}{Theorem}
\newtheorem{lemma}[theorem]{Lemma}

\crefname{observation}{Observation}{Observations}

\newtheorem{claim}{Claim}[theorem]
\crefname{claim}{Claim}{Claims}

\newtheorem{corollary}[theorem]{Corollary}

\newtheorem{conjecture}[theorem]{Conjecture}

\crefname{equation}{}{}
\crefformat{equation}{(#2#1#3)}
\crefrangeformat{equation}{(#3#1#4--#5#2#6)}
\crefmultiformat{equation}{(#2#1#3}{, #2#1#3)}{, #2#1#3}{, #2#1#3)}
\crefrangemultiformat{equation}{(#3#1#4--#5#2#6}{, #3#1#4--#5#2#6)}{, #3#1#4--#5#2#6}{, #3#1#4--#5#2#6)}

\newenvironment{subproof}[1][Proof]{
  
  \begin{proof}[#1]
}{
  \end{proof}
}

\newcommand{\define}[1]{{\color{theme}\textit{#1}}} 
\newcommand{\mathdefine}[1]{\mathcolor{theme}{#1}}

\newcommand\blfootnote[1]{%
  \begingroup
  \renewcommand\thefootnote{}\footnote{#1}%
  \addtocounter{footnote}{-1}%
  \endgroup
}

\title{\bf \LARGE Far-apart Erd\H{o}s--P\'{o}sa Property\\
of Tree Minors}

\author{\vspace{0.15cm} Raj Kaul}
\date{\vspace{-1.7cm}}

\begin{document}
\maketitle

\blfootnote{\textit{Date:} \today.\\School of Mathematics, Monash University, Melbourne, Australia (\texttt{raj.kaul@monash.edu}). Supported by an Australian Government Research Training Program Scholarship.}

\begin{abstract}
\noindent
We prove that trees have the far-apart Erd\H{o}s--P\'{o}sa property. 
More precisely, for each tree $T$, there exist functions $f,g:\mathbb{N}\rightarrow \mathbb{N}$ such that, for all $k,d\in \mathbb{N}$ and every graph $G$, either $G$ has $k$ subgraphs that are pairwise at distance greater than $d$ and each contains $T$ as a minor, or there exists $X\subseteq V(G)$ with $|X|\leq f(k)$ such that $G-B_G(X,g(d))$ is $T$ minor-free, where $B_G(X,r)$ is the set of vertices of $G$ that have distance at most $r$ from a vertex in $X$. 
The key feature is that the radius of the balls is independent of $k$. Moreover, this holds with $f(k)=2|V(T)|(k-1)$ and $g(d)\in \mathcal{O}_T(d)$. 
Finally, the result remains true when $G$ is a possibly infinite graph (but where $T$ remains finite), and our proof also extends to a version for infinite-sized packings.
\end{abstract}

\section{Introduction}
\label{sec:intro}

In 1965, \citet{EP1965} showed that there exists a function $f:\mathbb{N}\rightarrow \mathbb{N}$ such that, for every $k\in \mathbb{N}$ and every graph\footnote{In this paper, all graphs are simple and undirected. Furthermore, graphs are finite unless explicitly specified otherwise.}
$G$, either $G$ contains $k$ pairwise vertex-disjoint cycles, or 
there exists a set $X$ of at most $f(k)$ vertices in $G$ such that $G-X$ has no cycles.
The Erd\H{o}s--P\'{o}sa theorem is interesting because it establishes an approximate packing-covering duality: every cycle is covered by a set of vertices whose size depends only on the maximum number of disjoint cycles. This result has inspired countless extensions that put additional constraints on the cycles; see the survey of \citet{RAYMOND201725}.

The Erd\H{o}s--P\'{o}sa theorem may be restated in the language of graph minors\footnote{An \define{$H$ minor-model} (or a \define{minor-model of $H$}) in $G$ is a family $\set{X_v:v\in V(H)}$ of pairwise disjoint connected sets of vertices of $G$ such that $X_u$ and $X_v$ are adjacent whenever $uv\in E(H)$. We say that $H$ is a \define{minor} of $G$ if $G$ contains an $H$ minor-model. We often refer to $\bigcup_{v\in V(H)}X_v$ as an $H$ minor-model. If $H$ is not a minor of $G$, then we say that $G$ is \define{$H$ minor-free}.}
by replacing ``cycle'' with ``$K_3$ minor-model'', where two minor-models $\mathcal{M}_1, \mathcal{M}_2$ are disjoint if $(\bigcup\mathcal{M}_1)\cap (\bigcup\mathcal{M}_2)=\emptyset$. As a consequence of their Grid Minor Theorem, \citet{ROBERTSON198692} showed that, more generally, ``cycle'' may be replaced by ``$H$ minor-model'' where $H$ is a fixed planar graph. More precisely, there exists a function $f_H:\mathbb{N}\rightarrow\mathbb{N}$ such that, for every $k\in \mathbb{N}$ and every graph $G$, either $G$ contains $k$ pairwise vertex-disjoint $H$ minor-models, or there exists a subset $X\subseteq V(G)$ with $|X|\leq f_H(k)$ such that $G-X$ is $H$ minor-free. This striking extension of the Erd\H{o}s--P\'{o}sa theorem, called the \define{Erd\H{o}s--P\'{o}sa property of planar minors}, in fact characterises planar graphs, as it is false if $H$ is non-planar. 

Erd\H{o}s and P\'{o}sa proved their theorem with $f(k)\in\mathcal{O}(k \log k)$, which they showed is optimal. For fixed planar graphs $H$ that contain a cycle, \citet{TightEPfunctionForPlanarMinors} matched the bound for cycles by showing that $f_H(k)\in\mathcal{O}_H(k \log k)$, which is again optimal.
More can be said when $H$ is a forest. Indeed, \citet{ExForestMinors2013} showed that $f_H(k)\in \mathcal{O}_H(k)$, and, for trees $T$, \citet{dujmovic2025tight} showed that $f_T(k)=|V(T)|(k-1)$ is absolutely optimal.

Coarse graph theory is a recently developed field that studies the large-scale geometry of graphs.
One way to generalise Erd\H{o}s--P\'{o}sa properties to the coarse setting is to demand that the minor-models are pairwise far apart, and use small-radius balls for hitting instead of just vertices. The following definition was introduced by \citet{albrechtsen2026coarseerdhosposatheorem}. A graph $H$ is said to have the \define{far-apart Erd\H{o}s--P\'{o}sa property} if there exist functions $f,g:\mathbb{N}\rightarrow \mathbb{N}$ such that, for all $k,d\in \mathbb{N}$ and every graph $G$, either $G$ has $k$ minor-models of $H$ that are pairwise at distance greater than $d$, or there exists $X\subseteq V(G)$ with $|X|\leq f(k)$ such that $G-B_G(X,g(d))$ is $H$ minor-free, where $\mathdefine{B_G(X,r)}$ denotes the set of vertices of $G$ that have distance at most $r$ from a vertex in $X$.

\subsection{Our Results}

Our main theorem is a `far-apart' version of the Erd\H{o}s--P\'{o}sa property of tree minors, where there are either many pairwise far-apart $T$ minor-models, or a small number of small-radius balls that hit every $T$ minor-model. More strongly, we also allow the host graph $G$ to be infinite.

\begin{theorem}
\label{thm:main-intro}
For each tree $T$, there exist functions $f,g:\mathbb{N}\rightarrow \mathbb{N}$ such that, for all $k,d\in \mathbb{N}$ and every possibly infinite graph $G$, either $G$ has $k$ minor-models of $T$ that are pairwise at distance greater than $d$, or there exists $X\subseteq V(G)$ with $|X|\leq f(k)$ such that $G-B_G(X,g(d))$ is $T$ minor-free.
Moreover, this holds with $f(k)=2|V(T)|(k-1)$ and $g(d)\in \mathcal{O}_T(d)$.
\end{theorem}

The key feature of \cref{thm:main-intro} is that the radius of the balls is independent of $k$. A straightforward modification of the proof of \citet{dujmovic2025tight} yields $g(k,d)\in \mathcal{O}(kd)$, but this approach does not eliminate the dependence on $k$.

Another contribution of this paper is establishing the optimality, up to constant factors, of the functions $f$ and $g$ in \cref{thm:main-intro}, which we now briefly discuss. Firstly, $f(k)$ is optimal within a factor of $2$ (for $T$ fixed) because there is a lower bound of $f(k)\geq |V(T)|(k-1)$ in the $d=0$ case. Indeed, the complete graph on $|V(T)|k-1$ vertices does not have $k$ vertex-disjoint $T$ minor-models (since there are too few vertices), yet deleting $|V(T)|(k-1)-1$ vertices leaves a complete graph on $|V(T)|$ vertices, which contains $T$ as a minor. 
Secondly, $g(d)\geq d$ is necessary in the sense that there is no function $f$ such that \cref{thm:main-intro} holds with $g(d)=d-1$.\footnote{\textit{Proof.} Suppose that such an $f$ exists, and let $s\coloneqq f(2)+|V(T)|$. Let $G$ be the Cartesian product of $d$ copies of $K_s$ (also known as a Hamming graph). It is well-known that $\mathrm{diam}(G)=d$, so $G$ does not have two $T$ minor-models at distance greater than $d$. 
Now consider any set $X\subseteq V(G)$ with $|X|\leq f(2)$. To reach a contradiction, we show that $G-B_G(X,d-1)$ contains $T$ as a minor. For each $i\in [d]$, let $X_i\subseteq V(K_s)$ be the set of $i$th entries of vertices in $X$. Thus $|X_i|\leq |X|\leq f(2)$. Since $\dist_G(u,v)$ is the number of entries $u$ and $v$ differ in, $u\not\in B_G(X,d-1)$ if and only if $u_i\not\in X_i$ for all $i\in [d]$. It follows that $G-B_G(X,d-1)=(K_s-X_1)\,\square \cdots \square\, (K_s-X_d)$, which contains a complete graph on $|V(T)|$ vertices since $|V(K_s-X_i)|\geq s-f(2)=|V(T)|$. Hence $G-B_G(X,d-1)$ contains $T$ as a minor. $\blacksquare$}
\cref{thm:main-intro} is proved with $g(d)=500^{|V(T)|}d$; we do not optimise the dependence of $|V(T)|$ in $g$. In particular, we do not know if $g$ necessarily depends on $T$.

The main tool in our proofs is the following notion, which may be of independent interest.
A \define{$(d,R)$-coarsifier} of a possibly infinite graph $G$ is a partition $\mathscr{P}$ of $V(G)$ into non-empty connected sets such that, for each part $P\in \mathscr{P}$, there exists $v\in V(G)$ with $P\subseteq B_G(v,R)$; and $\dist_G(P,Q)>d$ for each anti-complete pair $\set{P,Q}\in \binom{\mathscr{P}}{2}$.
At a high level, coarsifiers allow us to lift the $d=1$ case of \cref{thm:main-intro} to the full version of \cref{thm:main-intro}.
This is because a packing of $T$ minor-models in the quotient $G/\mathscr{P}$ that are pairwise at distance greater than $1$
lifts to a far-apart packing in $G$, and radius-$1$ balls in $G/\mathscr{P}$ lift to small-radius balls in $G$. A significant portion of our proof is dedicated to constructing a coarsifier under reasonable ``local conditions''. Once we obtain a suitable coarsifier, the remaining step in proving \cref{thm:main-intro} is the $d=1$ case, which we establish by applying an extension of the argument by \citet{dujmovic2025tight} to $G/\mathscr{P}$.

The final contribution of this paper is the following version of \cref{thm:main-intro} for infinite-sized packings.

\begin{theorem}
\label{thm:main-infinite-packing}
For each tree $T$, there exists a constant $c>0$ such that, for all infinite cardinal numbers $\kappa$, every $d\in \mathbb{N}$, and every infinite graph $G$, either $G$ has $\kappa$ minor-models of $T$ that are pairwise at distance greater than $d$, or there exists $X\subseteq V(G)$ with $|X|<\kappa$ such that $G-B_G(X,cd)$ is $T$ minor-free.
\end{theorem}

In particular, setting $\kappa\coloneqq\aleph_0$ in \cref{thm:main-infinite-packing} gives the following corollary.

\begin{corollary}
\label{cor:aleph0-case}
For each tree $T$, there exists a constant $c>0$ such that, for every $d\in \mathbb{N}$ and every infinite graph $G$, either $G$ has $\aleph_0$ minor-models of $T$ that are pairwise at distance greater than $d$, or there exists a finite set $X\subseteq V(G)$ such that $G-B_G(X,cd)$ is $T$ minor-free.
\end{corollary}

\subsection{Related Results}

We now review the far-apart Erd\H{o}s--P\'{o}sa literature.

It was independently conjectured by Chudnovsky and Seymour\footnote{As noted in \cite{DujmovićFarApart,chudnovsky2026faraparterdhosposapropertylong}, the problem was discussed in March 2024 at the Barbados Graph Theory Workshop held at the Bellairs
Research Institute of McGill University.}
and by \citet{ahn.gollin:coarse-soda} that $K_3$ has the far-apart Erd\H{o}s--P\'{o}sa property, where the second set of authors proved it in the cases of arbitrary $k$ and $d=1$ with $g(d)=1$, and for $k=2$ and arbitrary $d$. The conjecture was proven for all $k,d\in \mathbb{N}$ by  \citet{DujmovićFarApart} with $g(d)\in \mathcal{O}(d)$, and was subsequently extended by \citet{chudnovsky2026faraparterdhosposapropertylong} to show that cycles of length $\ell$ have the far-apart Erd\H{o}s--P\'{o}sa property with $f(k)\in\mathcal{O}(\ell k \log k)$ and $g(d)\in\mathcal{O}(d)$. These results can be viewed as special cases of the following general conjecture of \citet{albrechtsen2026counterexampleconjecturedcoarsegrid}, which says that all planar graphs have the far-apart Erd\H{o}s--P\'{o}sa property with $g(d)$ linear in $d$.

\begin{conjecture}
[\cite{albrechtsen2026counterexampleconjecturedcoarsegrid}]
\label{conj:far-apart-planar}
For each planar graph $H$, there exists  a function $f:\mathbb{N}\rightarrow \mathbb{N}$ and a constant $c>0$ such that, for all $k,d\in \mathbb{N}$ and every graph $G$, either $G$ has $k$ minor-models of $H$ that are pairwise at distance greater than $d$, or there exists $X\subseteq V(G)$ with $|X|\leq f(k)$ such that $G-B_G(X,cd)$ is $H$ minor-free.
\end{conjecture}

Note that \citet{chudnovsky2026forbiddinganticompleteplanarminors} recently proved  \cref{conj:far-apart-planar} in the case of arbitrary $k$ and $d=1$ with $c=1$, thereby extending the results of \citet{ahn.gollin:coarse-soda}.

We use \cref{thm:main-intro} to prove \cref{conj:far-apart-planar} for the case when $H$ is a forest (see \cref{thm:far-apart-forests} in \cref{sec:proof}).

Another natural generalisation of  Erd\H{o}s--P\'{o}sa properties to coarse graph theory replaces ``minor-models'' by the notion of ``fat minors'', and uses small-radius balls for hitting instead of just vertices. \citet{GP23} conjectured this coarse version for $H=K_3$, called the coarse Erd\H{o}s--P\'{o}sa conjecture. Recently, \citet{albrechtsen2026coarseerdhosposatheorem} proved this conjecture, and also conjectured the same is true when $H$ is a forest. Their conjecture is incomparable to \cref{thm:main-intro} as neither immediately implies the other. 
This fat-minor variant of the Erd\H{o}s--P\'{o}sa property does not hold for planar graphs in general, as shown by \citet[Theorem 2]{albrechtsen2026counterexampleconjecturedcoarsegrid}. 

This paper is organised as follows. In \cref{sec:prelim}, we state preliminary definitions. In \cref{sec:extending}, we present straightforward extensions of existing ideas from the literature that we require in our proofs; and in \cref{sec:proof}, we prove \cref{thm:main-intro,thm:main-infinite-packing,thm:far-apart-forests}.

\section{Preliminary Definitions}
\label{sec:prelim}

In this paper, all graphs are simple and undirected. Furthermore, graphs are finite unless explicitly specified to be infinite, in which case their vertex sets are infinite. A \define{possibly infinite graph} is a graph or an infinite graph. A graph is \define{null} if it has no vertices, and \define{non-null} otherwise.

Let $\mathdefine{\mathbb{N}}$ be the set of positive integers. Let $\mathdefine{[0]}\coloneqq \emptyset$ and, for each $k\in \mathbb{N}$, let $\mathdefine{[k]}\coloneqq \set{1,\dots,k}$. If $U$ is a set, we denote by $\binom{U}{2}$ the set of all subsets of $U$ with size $2$. For each cardinal number $\kappa$, we let $\mathdefine{\ord(\kappa)}$ denote the least ordinal with cardinality $\kappa$. We refer the reader to \citet[Appendix A]{Diestel} for set-theoretic notation and facts that are used throughout this paper.

Let $G$ be a possibly infinite graph. We let $\mathdefine{V(G)}$ and $\mathdefine{E(G)}$ denote the set of vertices and edges of $G$. We say that a possibly infinite graph $H$ is a \define{subgraph} of $G$ if $V(H)\subseteq V(G)$ and $E(H)\subseteq E(G)$. Let $S$ be a set. The subgraph of $G$ \define{induced} on $S$ is the possibly infinite graph $\mathdefine{G[S]}$ with vertex set $S\cap V(G)$ and edge set $\binom{S}{2}\cap E(G)$. We let $\mathdefine{G-S}\coloneqq G[V(G)\setminus S]$. If $M\subseteq \binom{V(G)}{2}$, we let $\mathdefine{G-M}$ be the result of deleting the edges of $G$ that are in $M$.

If $G$ and $H$ are possibly infinite graphs, their union, denoted by $\mathdefine{G\cup H}$, is the possibly infinite graph with vertex set $V(G)\cup V(H)$ and edge set $E(G)\cup E(H)$. More generally, the union of $\set{G_1, G_2, \dots}$ may be written as $\bigcup_{k\geq 1}G_k$, and the union of an arbitrary family of possibly infinite graphs $\mathscr{P}$ may be written as $\mathdefine{\bigcup\mathscr{P}}$. 

A \define{separation} in $G$ is a pair $(A,B)$ of subsets of $V(G)$ such that $G=G[A]\cup G[B]$. We say that two subsets $A,B\subseteq V(G)$ are \define{adjacent} if there exists an edge of $G$ that has an endpoint in $A$ and an endpoint in $B$. If $A$ and $B$ are not adjacent, we say they are \define{anti-complete}.

A \define{path} is a graph with vertex set $\set{v_0,\dots, v_k}$ and edge set $\set{v_{i-1}v_i:i\in [k]}$, where $v_0,\dots, v_k$ are distinct. In particular, paths are never infinite in this paper. We usually refer to a path by the sequence $v_0\cdots v_k$ and refer to $v_0$ and $v_k$ as the first and last vertices, respectively. The length of a path $P$, denoted by $\mathdefine{\len(P)}$, is its number of edges.

Suppose that $X$ and $Y$ are vertices, sets of vertices, or subgraphs of $G$. An \define{$(X,Y)$-path} in $G$ is a path in $G$ such that its first vertex lies in $X$ and its last vertex lies in $Y$. 
The distance between $X$ and $Y$ in $G$, denoted by $\mathdefine{\dist_G(X,Y)}$, is the length of a shortest $(X,Y)$-path in $G$ if it exists, and is $\infty$ otherwise. 
We say that $G$ is \define{connected} if $\dist_G(x,y)<\infty$ for all $x,y\in V(G)$. 
We say that a set $S\subseteq V(G)$ is \define{connected in $G$} if $G[S]$ is connected.
Suppose $r\geq0$ is an integer. 
The ball of radius $r$ around $X$ in $G$ (or the radius-$r$ ball) is the set $\mathdefine{B_G(X,r)}\coloneqq \set{v\in V(G) : \dist_G(X,v)\leq r}$. Similarly, the sphere of radius $r$ around $X$ in $G$ is the set $\mathdefine{S_G(X,r)}\coloneqq \set{v\in V(G) : \dist_G(X,v)=r}$. 

Suppose $Z$ is a set of vertices or a subgraph of $G$. The \define{weak-radius} (in $G$) of $Z$ is the minimum integer $r\geq 0$ such that $Z\subseteq B_G(v,r)$ for some $v\in V(G)$. If no such $r$ exists, then $Z$ has weak-radius $\infty$. The \define{weak-diameter} (in $G$) of $Z$ is the minimum integer $D\geq0$ such that $\dist_G(x,y)\leq D$ for all pairs $x,y$ of vertices in $Z$. If no such $D$ exists, then $Z$ has weak-diameter $\infty$.

A \define{forest} is a graph with no cycles. A \define{tree} is a connected forest. A \define{leaf} of a forest is any vertex with degree at most $1$. We write $\mathdefine{\ell(F)}$ for the set of leaves of a forest $F$. For each integer $h\geq 0$, we let \define{$T_h$} denote the complete binary tree of height $h$.

A \define{connected partition} of $G$ is a partition $\mathscr{P}$ of $V(G)$ into connected sets of vertices. We denote by $\mathdefine{G/\mathscr{P}}$ the possibly infinite graph with vertex set $\mathscr{P}$, where $XY\in E(G/\mathscr{P})$ if and only if $X$ and $Y$ are adjacent sets of vertices in $G$.

Let $d\in \mathbb{N}$. A \define{$d$-packing} in $G$ is a family of subsets of $V(G)$ that are pairwise at distance greater than $d$ in $G$.

\section{Extending Existing Ideas}
\label{sec:extending}

This section presents some straightforward extensions of existing ideas from the literature that we require in \cref{sec:proof}.

\subsection{Well-Order-Decompositions}

This subsection proves some results about well-order-decompositions, a generalisation of path-decompositions that was introduced by \citet{nguyen2026linewidthpathwidth}.

A \define{well-order-decomposition} of a possibly infinite graph $G$ is a well-ordered family $\mathcal{W}\coloneqq (W_t)_t$ of subsets of $V(G)$, called \define{bags}, with the following two properties: (\define{vertex-property}) for each vertex $v\in V(G)$, the set of bags containing $v$ is a non-empty interval; and (\define{edge-property}) for each edge $uv\in E(G)$, there exists a bag that contains both $u$ and $v$. The \define{width} of $\mathcal{W}$ is $\max_t|W_t|-1$ if it exists, and is $\infty$ otherwise. The \define{well-order-width} of $G$, denoted by $\mathdefine{\wow(G)}$, is the minimum width of a well-order-decomposition of $G$. 

It is well-known that elements of a well-ordered set that are not the first element are either successors or limits. In well-order-decompositions, we call these \define{successor bags} or \define{limit bags}, respectively. We let $\mathdefine{[W_\alpha,W_\beta]}$ be the closed interval of bags in $\mathcal{W}$ with least bag $W_\alpha$ and greatest bag $W_\beta$.

Observe that, in a well-order-decomposition, a finite connected set of vertices of $G$ may project to a half-open interval of bags. Thus, we cannot directly apply standard tools, such as the Helly property for intervals, to the decomposition. We remedy this with the following definition. We say that $\mathcal{W}$ is \define{nice} if it has a last bag and each limit bag $W_\alpha$ can be written as $\bigcup_{s<\alpha} \bigcap_{s\leq t<\alpha} W_t$. Notice that we cannot lose the nice property by appending a bag. The \define{nice-well-order-width} of $G$, denoted by $\mathdefine{\nwow(G)}$, is the minimum width of a nice well-order-decomposition of $G$.

As shown in the following lemma, in a nice well-order-decomposition, a finite connected subset of $V(G)$ projects to a closed interval of bags. Then, by \cref{lem:well-order-Helly} below, the Helly property of intervals becomes usable.

\begin{lemma}
\label{lem:closed-intervals}
Let $(W_t)_t$ be a nice well-order-decomposition of a possibly infinite graph $G$. Then, for each finite  and non-empty connected subset $Z\subseteq V(G)$,
\begin{enumerate}[label=(\alph*)]
    \item the set of bags that intersect $Z$ is a closed interval,\label{item:closed-intervals:Z}
    \item if $(W_t)_t$ has finite width, then the set of bags that intersect $B_G(Z,1)$ is a closed interval.\label{item:closed-intervals:B(Z,1)}
\end{enumerate}
\end{lemma}

\begin{proof}
For each $v\in V(G)$, let $I_v$ be the set of bags that contain $v$.

We first prove \ref{item:closed-intervals:Z}. Consider any $v\in Z$. Let $W_\ell$ be the least bag that contains $v$. We begin by showing that there is a greatest bag $W_\beta$ that contains $v$, which, along with the vertex-property, implies that $I_v=[W_\ell, W_\beta]$. Note that if $v$ lies in the last bag of $\mathcal{W}$, then $W_\beta$ is the last bag of $\mathcal{W}$. So we may assume $v$ does not lie in the last bag of $\mathcal{W}$. Then there exists a least bag $W_\alpha$ with $W_\ell < W_\alpha$ such that $v\not\in W_\alpha$. If $W_\alpha$ is a successor bag, then $W_\beta$ is its predecessor. Otherwise, $W_\alpha$ is a limit bag such that $v$ lies in $\bigcap_{\ell \leq t < \alpha}W_t$, which, by the nice property, implies that $v\in W_\alpha$, a contradiction. Hence, each $I_v$ is a closed interval of bags. Finally, since $Z$ is connected, the edge-property implies that $\bigcup_{v\in Z}I_v$ is an interval. In fact, it is a closed interval since each $I_v$ is closed and $Z$ is finite. This proves \ref{item:closed-intervals:Z}.

Next, we prove \ref{item:closed-intervals:B(Z,1)}. Since $B_G(Z,1)$ is connected, the edge-property implies that the set of bags $I$ that intersect $B_G(Z,1)$ is an interval. Let $W_\ell$ be the least bag that intersects $B_G(Z,1)$. By \ref{item:closed-intervals:Z}, there is a greatest bag $W_\beta$ that intersects $Z$. Since $Z\subseteq \bigcup_{\ell\leq t\leq \beta}W_t$, the edge-property implies that $N_G(Z)\subseteq \bigcup_{\ell\leq t\leq \beta}W_t$. Therefore, the vertex-property implies that $N_G(Z)\cap \bigcup_{t\geq \beta}W_t = N_G(Z)\cap W_\beta \eqqcolon Z'$. Note that, for each $v\in Z'$, $W_\beta\in I_v$ and, by \ref{item:closed-intervals:Z}, $I_v$ is a closed interval. Furthermore, since $W_\beta$ is finite, so is $Z'$, thus $I'\coloneqq \bigcup_{v\in Z'}I_v$ is a closed interval. Then \ref{item:closed-intervals:B(Z,1)} follows from $I=[W_\ell,W_\beta]\cup I'$.
\end{proof}

The proof of the following lemma is standard. We include it for completeness.

\begin{lemma}\label{lem:well-order-Helly}
For every well-ordered set $W$, for every family $\mathcal{I}$ of non-empty closed intervals in $W$ and for every cardinal number $\kappa$, either $\mathcal{I}$ contains $\kappa$ pairwise disjoint intervals, or there exists $X\subseteq W$ with $|X|<\kappa$ that intersects every interval in $\mathcal{I}$.
\end{lemma}

\begin{proof}
The result is trivial if $\mathcal{I}=\emptyset$, so we may assume $\mathcal{I}\not=\emptyset$. Suppose that $\mathcal{I}$ does not have a hitting set of size less than $\kappa$. The following transfinite induction defines a set $\set{I_\alpha : \alpha < \ord(\kappa)}$ of $\kappa$ pairwise disjoint intervals in $\mathcal{I}$.

We recursively define intervals $I_\alpha\in \mathcal{I}$ for all $\alpha<\ord(\kappa)$ such that $I_\alpha$ has the minimum possible right-endpoint among all intervals in $\mathcal{I}$ that are disjoint from $\bigcup_{\beta <\alpha}I_\beta$.
Suppose $I_\beta$ have been defined for all $\beta<\alpha$. Since the set $R$ of right-endpoints of $\set{I_\beta : \beta < \alpha}$ has size $|R|=|\alpha|<\kappa$, $R$ is not a hitting set for $\mathcal{I}$ by assumption. Hence, there exists $I\in \mathcal{I}$ that is disjoint from $R$. 
Assume for a contradiction that $I\cap I_\gamma\not=\emptyset$ for some $\gamma<\alpha$, and consider the minimum such $\gamma$.
Then $I$ is disjoint from $\bigcup_{\beta < \gamma}I_\beta$ and, since $I$ does not contain the right-endpoint of $I_\gamma$, the right-endpoint of $I$ is less than that of $I_\gamma$. This contradicts the definition of $I_\gamma$. 
Therefore, the set of intervals in $\mathcal{I}$ that are disjoint from $\bigcup_{\beta <\alpha}I_\beta$ is non-empty. Among these intervals, we may choose $I_\alpha$ with the minimum possible right-endpoint.
\end{proof}

Next, we prove a version of the Pathwidth Theorem of \citet{BIENSTOCK1991274} for nice-well-order-width. We emphasise that our proof is a straightforward adaptation of the proof of \citet{seymour2023shorter} with our definitions substituted in. See \citet{diestel1995graph} for another short proof of the Pathwidth Theorem.

Let $G$ be a possibly infinite graph. For well-order-decompositions $\mathcal{W}$ and $\mathcal{W}'$ of $G$, we write $\mathdefine{\mathcal{W} \preccurlyeq \mathcal{W}'}$ if $\mathcal{W}$ is an initial segment of $\mathcal{W}'$.

We say that the triple $(A,B,\mathcal{W})$ is \define{$w$-good} in $G$, if $(A,B)$ is a separation of $G$ and $\mathcal{W}$ is a nice well-order-decomposition of $G[A]$ with width at most $w$ and last bag equal to $A\cap B$.

For separations $(A,B)$ and $(A',B')$ of $G$, we write $\mathdefine{(A,B)\subseteq (A',B')}$ if $A\subseteq A'$ and $B\supseteq B'$. Suppose $(A,B,\mathcal{W})$ and $(A',B',\mathcal{W}')$ are $w$-good in $G$. We say that $(A',B',\mathcal{W}')$ \define{extends} $(A,B,\mathcal{W})$, and write $\mathdefine{(A,B,\mathcal{W})\leq (A',B',\mathcal{W}')}$, if $(A,B)\subseteq (A',B')$; $|A\cap B|\geq |A'\cap B'|$; and $\mathcal{W} \preccurlyeq \mathcal{W}'$.
Note that $\leq$ defines a partial order on the set of $w$-good triples of $G$.

\begin{lemma}\label{lem:maximal-elem}
For each $w$-good triple of $G$, the set of $w$-good triples that extend it has a $\leq$-maximal element.
\end{lemma}

\begin{proof}
Fix a $w$-good triple of $G$ and let $\mathcal{P}$ be the set of $w$-good triples of $G$ that extend it. Then $\mathcal{P}$ is non-empty. We apply Zorn's lemma to $(\mathcal{P},\leq)$. Consider any infinite chain $\set{(X_s, Y_s,\mathcal{W}_s)}_{s\in I}$ in $\mathcal{P}$ where, without loss of generality, $(X_s, Y_s,\mathcal{W}_s)\leq (X_t, Y_t,\mathcal{W}_t)$ if and only if $s\leq t$. We show that $\set{(X_s, Y_s,\mathcal{W}_s)}_{s\in I}$ has an upper-bound.

Let $X\coloneqq \bigcup_s X_s$ and $Y\coloneqq \bigcap_s Y_s$. First, observe that $(X,Y)$ is a separation of $G$. Indeed, consider any $v\in V(G)$. If $v\not\in Y$, then there exists $s\in I$ such that $v\not\in Y_s$, so $v\in X_s \subseteq X$ since $(X_s,Y_s)$ is a separation of $G$. Thus $X\cup Y=V(G)$. Furthermore, if there is an edge $uv\in E(G)$ with $u\in X\setminus Y$ and $v\in Y\setminus X$, then there exists $t\in I$ such that $u\not\in Y_t$, so $u\in X_t \setminus Y_t$. This, along with $v\in Y\setminus X \subseteq Y_t\setminus X_t$, contradicts $(X_t,Y_t)$ being a separation of $G$.

We require the following claim.

\begin{claim}\label{clm:nice}
$X\cap Y=\bigcup_i \bigcap_{j\geq i}(X_j\cap Y_j)$.
\end{claim}

\begin{subproof}
Consider any $v\in X\cap Y$. Then $v\in (\bigcup_s X_s)\cap (\bigcap_t Y_t)$, so there exists $s\in I$ such that $v\in X_s$. Also, $v\in Y_t$ for all $t\in I$. Since $\set{X_k}_k$ is increasing in $k$, $v\in X_k$ for all $k\geq s$. Thus $v\in X_k\cap Y_k$ for all $k\geq s$, implying $v\in \bigcup_i \bigcap_{j\geq i}(X_j\cap Y_j)$. Hence $X\cap Y\subseteq \bigcup_i \bigcap_{j\geq i}(X_j\cap Y_j)$. For the reverse inclusion,  consider any $v\in \bigcup_i \bigcap_{j\geq i}(X_j\cap Y_j)$. Then there exists $i\in I$ such that $v\in X_j\cap Y_j$ for all $j\geq i$. Thus $v\in \bigcup_s X_s$ and, since $\set{Y_t}_t$ is decreasing in $t$, $v\in \bigcap_t Y_t$. Therefore $v\in X\cap Y$. Hence $X\cap Y\supseteq \bigcup_i \bigcap_{j\geq i}(X_j\cap Y_j)$, which proves the claim.
\end{subproof}

Second, we show that $(X_s, Y_s) \subseteq (X,Y)$ and $|X_s\cap Y_s|\geq |X\cap Y|$ for each $s\in I$. Since $X_s \subseteq X$ and $Y_s \supseteq Y$, we have $(X_s, Y_s)\subseteq (X,Y)$. Next, by \cref{clm:nice}, $X\cap Y=\liminf_{j\in I}(X_j\cap Y_j)$, thus $|X\cap Y|\leq \liminf_{j\in I}|X_j\cap Y_j|$ by Fatou's lemma. Therefore, since $|X_j\cap Y_j|\leq |X_s\cap Y_s|$ whenever $j\geq s$, we have $|X\cap Y| \leq |X_s\cap Y_s|$.

Lastly, since $\mathcal{W}_s$ is an initial segment of $\mathcal{W}_t$ whenever $s\leq t$, $\bigcup_s\mathcal{W}_s$ is a well-order-decomposition of $G[X]$ of width at $w$. 
Moreover, every limit bag $W_\alpha$ of $\bigcup_s\mathcal{W}_s$ is a limit bag of some $\mathcal{W}_s$, which is nice, hence  $W_\alpha=\bigcup_{s<\alpha}\bigcap_{s\leq t<\alpha}W_t$. By \cref{clm:nice}, appending $X\cap Y$ to $\bigcup_s\mathcal{W}_s$ produces a well-order-decomposition $\mathcal{W}$ of $G[X]$ with width at most $w$, last bag equal to $X\cap Y$, and $\mathcal{W}_s\preccurlyeq \mathcal{W}$ for all $s\in I$. Furthermore, $\mathcal{W}$ is nice since the only new limit bag compared to $\bigcup_s\mathcal{W}_s$ is $X\cap Y$.

It follows that $(X,Y,\mathcal{W})$ is an upper-bound of $\set{(X_s, Y_s,\mathcal{W}_s)}_{s\in I}$. Hence the claim follows from Zorn's lemma.
\end{proof}

\begin{lemma}\label{lem:diestel-seymour}
Let $w$ and $t$ be non-negative integers with $t\leq w+2$, let $T$ be a $t$-vertex tree, and let $G$ be a possibly infinite graph with $\nwow(G)>w$. Then there exists a separation $(A,B)$ of $G$ with $|A\cap B|=t$, and there exists a $T$ minor-model $(X_1, \dots, X_t)$ in $G[A]$ such that each $X_i$ intersects $A\cap B$. Moreover, there exists a nice well-order-decomposition $\mathcal{W}$ of $G[A]$ such that
\begin{itemize}
    \item if $t=w+2$, then $(A,B,\mathcal{W})$ is $(t-1)$-good;
    \item if $t<w+2$, then $(A,B,\mathcal{W})$ is $\leq$-maximal $w$-good.
\end{itemize}
\end{lemma}

\begin{proof}
In the base case of $t=0$, note that $(\emptyset, V(G),(\emptyset))$ is $w$-good. Thus, by \cref{lem:maximal-elem}, there exists a $\leq$-maximal $w$-good triple that extends it, which proves the base case.

Now assume $1\leq t\leq w+2$ and the hypothesis holds for values less than $t$. Choose a leaf $\ell$ of $T$. By induction, there exists a separation $(A,B)$ of $G$ with $|A\cap B|=t-1$ and a $T-\ell$ minor-model $(X_1, \dots, X_{t-1})$ in $G[A]$ such that each $X_i$ intersects $A\cap B$. Moreover, there exists a nice well-order-decomposition $\mathcal{W}$ of $G[A]$ such that $(A,B,\mathcal{W})$ is $\leq$-maximal $w$-good. 

We choose $v\in B\setminus A$ as follows: If $t=1$, then $B\setminus A\not=\emptyset$ since $\nwow(G[A])\leq w <\nwow(G)$. In this case, choose any $v\in B\setminus A$. If $t\geq 2$, let $X_k$ be the branch set corresponding to the neighbour of $\ell$ in $T$, and let $u\in X_k\cap A\cap B$. Notice that, if $u$ has no neighbour in $B\setminus A$, then, by letting $\mathcal{U}$ be obtained from $\mathcal{W}$ by appending $A\cap (B\setminus \set{u})$, we find that $(A,B\setminus \set{u},\mathcal{U})$ is $w$-good and extends $(A,B,\mathcal{W})$, a contradiction. Hence, $N_G(u) \setminus A\not=\emptyset$, and we may choose any $v\in N_G(u) \setminus A$. This completes the definition of $v$. 

By setting $X_t\coloneqq \set{v}$, we find that $(X_1, \dots, X_t)$ is a $T$ minor-model in $G[A\cup \set{v}]$ such that each $X_i$ intersects $(A\cup \set{v})\cap B$. Let $\mathcal{V}$ be obtained from $\mathcal{W}$ by appending $(A\cup \set{v})\cap B$. If $t=w+2$, then $(A\cup \set{v},B,\mathcal{V})$ is $(t-1)$-good, as required. Hence, from here on we assume that $t<w+2$. 

Since $t<w+2$, it follows that $(A\cup \set{v},B,\mathcal{V})$ is $w$-good. Thus, by \cref{lem:maximal-elem}, there exists a $\leq$-maximal $w$-good triple $(A',B',\mathcal{W}')$ that extends it. Hence $t=|(A\cup \set{v})\cap B|\geq |A'\cap B'|$. 
Moreover, since $(A,B,\mathcal{W})$ is $\leq$-maximal $w$-good; $(A,B) \subset (A',B')$; and $\mathcal{W}\prec \mathcal{W'}$, we have $|A'\cap B'|>|A\cap B|=t-1$. Thus $|A'\cap B'|=t$. 

Assume for a contradiction that there exists a separation $(P,Q)$ of $G$ with order less than $t$ such that $(A\cup \set{v},B)\subseteq (P,Q)\subseteq (A',B')$. By choosing such a $(P,Q)$ with minimum possible order, Menger's theorem yields a set $\mathcal{R}$ of $|P\cap Q|$ pairwise vertex-disjoint $(P, B')$-paths in $G$. This is true even when $G$ is infinite since the order of $(P,Q)$ is less than $t$; see \citet[Proposition 8.4.3]{Diestel}. We may assume that each path has only one vertex in $P$ and only one in $B'$, and hence in $A'\cap B'$. Now let $H\coloneqq G[P]\cup \bigcup\mathcal{R}$, and write $\mathcal{W}\eqqcolon (W_t)_t$ and $\mathcal{W}'\eqqcolon (W_s')_s$. Since $H\subseteq G[A']$, intersecting each bag of $\mathcal{W}'$ with $V(H)$ gives a nice well-order-decomposition $\mathcal{X}=(V(H)\cap W_s')_s$ of $H$ with width at most $w$ and last bag equal to the set of endpoints in $A'\cap B'$ of the paths in $\mathcal{R}$.
Moreover, since $G[A\cup \set{v}]\subseteq H$ and $\mathcal{V}\preccurlyeq \mathcal{W}'$, we have $\mathcal{V}\preccurlyeq \mathcal{X}$. Now, for each $R\in \mathcal{R}$, let $v_R$ be its endpoint in $P\cap Q$. In each bag of $\mathcal{X}$, replace each occurrence of a vertex in $R$ by $v_R$. This produces a well-order-decomposition $\mathcal{X}'$ of $G[P]$ with width at most $w$ and last bag equal to $P\cap Q$. 
Moreover, since each $R$ is finite and connected, the set of bags of $\mathcal{X}$ that meet it is a closed interval by \cref{lem:closed-intervals}\ref{item:closed-intervals:Z}. Consequently, $\mathcal{X}'$ remains nice. Furthermore, since $A\cup \set{v}\subseteq P$, we maintain $\mathcal{V}\preccurlyeq \mathcal{X}'$. Therefore $(P,Q,\mathcal{X}')$ is $w$-good and extends $(A,B,\mathcal{W})$, a contradiction. It follows that there is no such separation $(P,Q)$. Hence, by Menger's theorem, there exists a set of $t$ pairwise vertex-disjoint $(A\cup \set{v},B')$-paths in $G$. Combining these paths with $(X_1, \dots, X_t)$ gives a model of $T$ such that each branch set intersects $A'\cap B'$.
\end{proof}

\begin{corollary}\label{cor:nwow-forest}
For every forest $F$ and every possibly infinite graph $G$, if $\nwow(G) \geq |V(F)|-1$, then $G$ contains $F$ as a minor.
\end{corollary}

\subsection{Induced Erd\H{o}s--P\'{o}sa Property of Tree Minors}

The following lemma proves the $d=1$ case of \cref{thm:main-intro}. We emphasise that our proof is a straightforward adaptation of the proof of \citet{dujmovic2025tight}.

\begin{lemma}
\label{lem:infinite-induced-DJMM}
For each tree $T$, for each cardinal number $\kappa$ and every possibly infinite graph $G$, either $G$ has a $1$-packing of $\kappa$ minor-models of $T$, or there exist $\mu<\kappa$ and $X\subseteq V(G)$ with $|X|\leq |V(T)|\cdot \mu$ such that $G-B_G(X,1)$ is $T$ minor-free.
\end{lemma}

\begin{proof}
We may assume that for all $\mu < \kappa$ there is no $X\subseteq V(G)$ with $|X|\leq |V(T)|\cdot \mu$ such that $G-B_G(X,1)$ is $T$ minor-free. The following transfinite induction defines a set $\set{A_\alpha : \alpha < \ord(\kappa)}$ of $\kappa$ pairwise disjoint and anti-complete sets of vertices of $G$ such that $G[A_\alpha]$ contains $T$ as a minor for all $\alpha<\ord(\kappa)$.

We recursively define a sequence of pairs $(A_\alpha,B_\alpha)$ for all $\alpha < \ord(\kappa)$ such that: $(A_\alpha,B_\alpha)$ is a separation of $G-B_G(\bigcup_{\beta<\alpha}A_\beta,1)$ with order at most $|V(T)|$; $G[A_\alpha]$ contains $T$ as a minor; and $G[A_\alpha]-(A_\alpha\cap B_\alpha)$ is $T$ minor-free. Suppose $(A_\beta,B_\beta)$ have been defined for all $\beta<\alpha$. Let $G'\coloneqq G-B_G(\bigcup_{\beta<\alpha}A_\beta,1)$ and let $X\coloneqq \bigcup_{\beta<\alpha}(A_\beta\cap B_\beta)$.
Observe that, as in \Cref{fig:union-of-components}, each member of $\set{G'}\cup\set{G[A_\beta]-B_G(A_\beta\cap B_\beta,1) : \beta<\alpha}$ is a union of components of $G-B_G(X,1)$. Therefore, $G-B_G(X,1)$ is $T$ minor-free if and only if $G'$ is $T$ minor-free. Since $\alpha<\ord(\kappa)$, $|\alpha|<\kappa$. Moreover, since $|X|\leq |V(T)|\cdot |\alpha|$, our initial assumption implies that $G-B_G(X,1)$ contains $T$ as a minor. Hence, $G'$ contains $T$ as a minor.

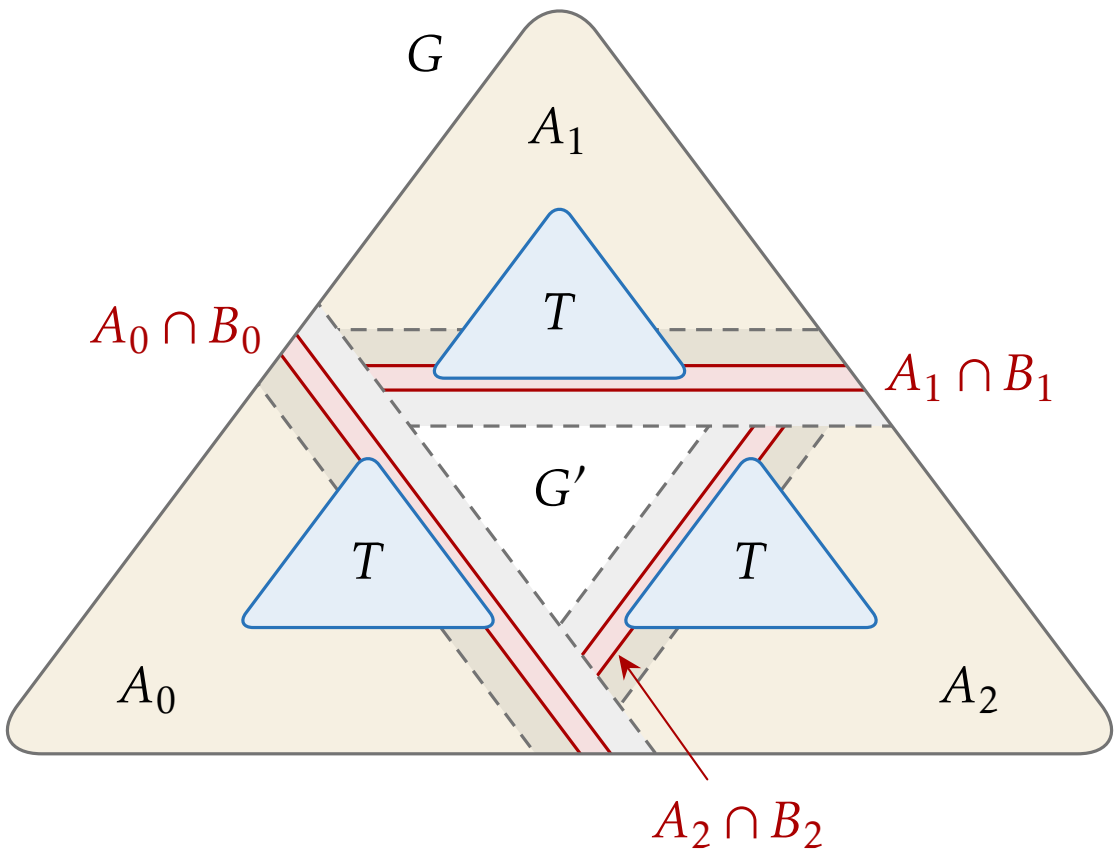
\begin{figure}[bht]
    \centering
    \begin{tikzpicture}[scale=0.85] 
        \def\outline{(0,3.75) -- (-4.5,-2.25) -- (4.5,-2.25) -- cycle}
        \begin{scope}
            \clip[rounded corners=0.4cm] \outline;
            \foreach \angle/\d in {-126.87/0.75, 0/0.3, 126.87/0.75} {
                \begin{scope}[rotate=\angle, shift={(0,\d)}]
                    \fill[white] (-7,0) rectangle (7,7);
                    \fill[DarkGoldenrod!12] (-7,0.28) rectangle (7,7);
                    \fill[figgrey, opacity=0.12] (-7,0) rectangle (7,0.75);
                    \draw[ball, fill=none] (-7,0) -- (7,0) (-7,0.75) -- (7,0.75);
                    \draw[region=theme] (-7,0.28) rectangle (7,0.47);
                \end{scope}
            }
        \end{scope}
        \draw[figgrey, rounded corners=0.4cm] \outline;
        \foreach \x/\y in {-1.49/-0.75, 0/1.19, 1.49/-0.75} {
            \draw[region=figblue, rounded corners=0.12cm, shift={(\x,\y)}, scale=0.23] \outline;
            \node at (\x,\y) {$T$};
        }

        \node at (-1.05,3.2) {$G$};
        \node at (-3.2,-1.75) {$A_0$};
        \node at (0,2.6) {$A_1$};
        \node at (3.2,-1.75) {$A_2$};
        \node at (0,-0.17) {$G'$};
        \node[theme, left] at (-2.13,1.05) {$A_0\cap B_0$};
        \node[theme, right] at (2.37,0.68) {$A_1\cap B_1$};
        \node[theme] (third) at (1.4,-2.8) {$A_2\cap B_2$};
        \draw[->, theme, line width=0.4pt] (third) -- (0.46,-1.48);
    \end{tikzpicture}
    \caption{The sets $A_\beta$  in the proof of \cref{lem:infinite-induced-DJMM} with $\alpha=3$.}
    \label{fig:union-of-components}
\end{figure}

Next, we show that there exists a $(|V(T)|-1)$-good triple $(A,B,\mathcal{W})$ in $G'$ such that $G'[A]$ contains $T$ as a minor. If $\nwow(G')<|V(T)|$, then let $\mathcal{W}$ be a minimum width nice well-order-decomposition of $G'$ and append an empty bag to $\mathcal{W}$. Then $(V(G'),\emptyset,\mathcal{W})$ is $(|V(T)|-1)$-good and, as we have already shown, $G'$ contains $T$ as a minor. On the other hand, if $\nwow(G')\geq |V(T)|$, then by \cref{lem:diestel-seymour}, there exists a separation $(A,B)$ of $G'$ with $|A\cap B|=|V(T)|$ such that $G'[A]$ contains $T$ as a minor, and there exists a well-order-decomposition $\mathcal{W}$ of $G'[A]$ such that $(A,B,\mathcal{W})$ is $(|V(T)|-1)$-good.

Now write $\mathcal{W}=(W_t)_t$. For each finite connected subgraph $H\subseteq G'[A]$ that contains $T$ as a minor, let $I_H$ be the set of bags that intersect $V(H)$. Note that at least one such $H$ exists by choice of $(A,B,\mathcal{W})$ and the fact that $T$ is finite and connected. Thus, by \cref{lem:closed-intervals}\ref{item:closed-intervals:Z}, $I_H$ has a maximum. Let $W_\ell$ be the least bag that is the maximum of some $I_H$. Then $(A_\alpha,B_\alpha)\coloneqq (\bigcup_{t\leq \ell}W_t,\bigcup_{t\geq \ell}W_t\cup B)$ is a separation of $G'$ with order at most $|W_\ell|\leq |V(T)|$, such that $G[A_\alpha]=G'[A_\alpha]$ contains $T$ as a minor. Furthermore, note that $G[A_\alpha]-(A_\alpha\cap B_\alpha)=G'[A_\alpha]-(A_\alpha\cap B_\alpha)$, so if $G[A_\alpha]-(A_\alpha\cap B_\alpha)$ contains $T$ as a minor, then, by letting $H$ be a minimal subgraph of $G'[A_\alpha]-(A_\alpha\cap B_\alpha)$ that contains $T$ as a minor, we find that $H$ is a finite connected subgraph of $G'[A_\alpha]=G'[\bigcup_{t\leq \ell}W_t]$ such that $\max I_H < W_\ell$, contradicting the choice of $W_\ell$. It follows that $G[A_\alpha]-(A_\alpha\cap B_\alpha)$ is $T$ minor-free.
\end{proof}

\section{The Proof}
\label{sec:proof}

\subsection{Finding a Coarsifier}

Recall that a \define{$(d,R)$-coarsifier} of a possibly infinite graph $G$ is a partition $\mathscr{P}$ of $V(G)$ into non-empty connected sets of weak-radius at most $R$ such that $\dist_G(A,B)>d$ for every anti-complete pair $\set{A,B}\in \binom{\mathscr{P}}{2}$.

Let $U$ be any set. We say that a subdivision $S$ of $T_h$ is \define{$U$-avoiding} if $\ell(S)\cap U=\emptyset$. We say that $G$ is \define{$(h,r,U)$-clean} if $G$ contains no $U$-avoiding subdivision of $T_h$ with weak-radius at most $r$.

A \define{$(v,h,r,U)$-spike} is a tree $Y$, with $\ell(Y)\cap U=\emptyset$, that may be obtained by first taking three copies of $T_{h-2}$ and making their roots adjacent to a new vertex $v$, and then subdividing any number of edges while maintaining the property that $B_Y(v,r)=V(Y)$.

A vertex $v\in V(G)$ is \define{$(h,r,U)$-rich in $G$} if there exists a $(v,h,r,U)$-spike in $G$.

\begin{theorem}\label{thm:coarsifer-technical}
Let $h,d\in \mathbb{N}$ with $h\geq 2$. Define $d_n,D_n,r_n,\Delta_n,e_n,t_n,\delta_n,s_n,R_n\in \mathbb{N}$ for all $n\in \set{2,\dots, h}$ such that
\begin{align*}
d_2&=D_2=d, & r_2&=1,\\ \Delta_n&=2(4D_n+1), & e_n&=2\Delta_n+2D_n+3,\\
t_n&=\Delta_n+2e_n, & \delta_n&=\max\set{\Delta_n+t_n,r_n}+1,\\
d_{n+1}&=d_n+2(e_n+1), & D_{n+1}&=4(\delta_n+e_n),\\
r_{n+1}&=2r_n+2t_{n+1}+\delta_n+e_n,
\intertext{and}
s_h&=\max\set{4r_h,2r_h+\delta_h+e_h}, & R_h&=2r_h+\delta_h+2e_h,\\
s_n&=s_{n+1}+3e_n+2, & R_n&=R_{n+1}+3e_n+2.
\end{align*}
Then, for all $n\in \set{2,3,\dots,h}$ and for every set $U$, every $(h,s_n,U)$-clean possibly infinite graph $G$ that satisfies \eqref{eq:sphere-property} has a $(d_n,R_n)$-coarsifier. \begin{equation}\label{eq:sphere-property}
\parbox{0.7\linewidth}{
    For each $v\in V(G)$ and each $\alpha \leq t_n$, if $S_G(v, \alpha)$ contains three vertices that are pairwise at distance greater than $D_n$ in $G$, then $B_G(v,\alpha)$ contains an $(n,r_n,U)$-rich vertex of $G$.} \tag{$*$}
\end{equation}
\end{theorem}

\begin{proof}
We fix $h\geq 2$ and proceed by induction on $n$. Our induction starts at $n=h$. We begin by proving some lemmas that will be used for all $n\in \set{2, 3, \dots, h}$.

Note that each component of $G$ is $(h,s_n,U)$-clean and satisfies property \eqref{eq:sphere-property}. Furthermore, since the union of $(d_n,R_n)$-coarsifiers over the components of $G$ gives a $(d_n,R_n)$-coarsifier of $G$, we may assume that $G$ is connected.

We define a subset $\mathdefine{\pi}\subseteq V(G)$ as follows: If $G$ has no $(n,r_n,U)$-rich vertices, then let $\pi$ consist of an arbitrarily chosen vertex of $G$. Otherwise, let $\pi$ be the set of $(n,r_n,U)$-rich vertices of $G$.

Observe that $\dist_G(\pi,v)<\infty$ for all $v\in V(G)$.

The following claim is used throughout the proof without explicit reference.
\begin{claim}
\label{clm:basic-inequality}
$d_n\leq D_n<\Delta_n$.
\end{claim}

\begin{subproof}
The second inequality follows trivially from the definition $\Delta_n=2(4D_n+1)$. For the first inequality, note that it holds for $n=2$ since $d_2=D_2=d$. Then, inductively we find $d_{n+1}=d_n+2(e_n+1)\leq D_n+2(e_n+1) \leq e_n+2(e_n+1)\leq 4e_n\leq D_{n+1}$.
\end{subproof}

For each $v\in V(G)$ and each $\alpha\geq0$, define the upper and lower hemispheres of $S_G(v,\alpha)$ to be
\begin{align*}
    \mathdefine{H^+(v,\alpha)}&\coloneqq \set{u\in S_G(v,\alpha) : \dist_G(\pi,u)>\dist_G(\pi,v)-\alpha+2D_n}\\
    \mathdefine{H^-(v,\alpha)}&\coloneqq S_G(v,\alpha)\setminus H^+(v,\alpha)
\end{align*}

\begin{lemma}\label{lem:balls-in-a-sphere}
If $v\in V(G)$ and $\alpha \leq t_n$ such that $\dist_G(\pi,v)>\alpha$, then
\begin{enumerate}[label=(\alph*)]
    \item $H^+(v,\alpha)$ has weak-radius at most $D_n$;\label{item:balls-in-a-sphere:upper}
    \item if there exists $w\in S_G(v,\alpha)$ such that $\dist_G(\pi,w)>\dist_G(\pi,v)-\alpha+4D_n$, then $H^-(v,\alpha)$ has weak-radius at most $D_n$.\label{item:balls-in-a-sphere:lower}
\end{enumerate}
\end{lemma}

\begin{proof}
By \eqref{eq:sphere-property}, if $S_G(v,\alpha)$ has three vertices that are pairwise at distance greater than $D_n$ in $G$, then $\pi\cap B_G(v,\alpha)\not=\emptyset$, so $\dist_G(\pi,v)\leq \alpha$, a contradiction. Consequently, there exist vertices $x,y\in S_G(v,\alpha)$ such that $S_G(v,\alpha)\subseteq B_G(x,D_n)\cup B_G(y,D_n)$.

We now prove \ref{item:balls-in-a-sphere:upper}. Note that $H^+(v,\alpha)\subseteq S_G(v,\alpha)\subseteq B_G(x,D_n)\cup B_G(y,D_n)$. Let $z$ be the vertex on a shortest $(\pi,v)$-path such that $\dist_G(\pi,z)=\dist_G(\pi,v)-\alpha$. Then $z\in S_G(v,\alpha) \subseteq B_G(x,D_n)\cup B_G(y,D_n)$. Without loss of generality, $z\in B_G(x, D_n)$. Observe that, for every $u\in B_G(x,D_n)$,
\[\dist_G(\pi,u)\leq \dist_G(\pi,z)+\dist_G(z,u)\leq (\dist_G(\pi,v)-\alpha)+2D_n,\]
thus $u\not\in H^+(v,\alpha)$. Hence, $H^+(v,\alpha)\cap B_G(x,D_n)=\emptyset$, which implies that $H^+(v,\alpha)\subseteq B_G(y,D_n)$, as required.

Next, we prove \ref{item:balls-in-a-sphere:lower}. Note that $H^-(v,\alpha) \subseteq S_G(v,\alpha)\subseteq B_G(x,D_n)\cup B_G(y,D_n)$.
We are given $w\in S_G(v,\alpha)$ such that $\dist_G(\pi,w)>\dist_G(\pi,v)-\alpha+4D_n$. Thus $w\in H^+(v,\alpha)$, which implies $w\in B_G(y,D_n)$ by our previous considerations. Observe that, for every $u\in B_G(y,D_n)$,
\begin{align*}
    \dist_G(\pi,u)&\geq \dist_G(\pi,w)-\dist_G(w,u)\\
    &>(\dist_G(\pi,v)-\alpha+4D_n)-2D_n=\dist_G(\pi,v)-\alpha+2D_n.
\end{align*}
Hence, $B_G(y,D_n)\cap S_G(v, \alpha)\subseteq H^+(v,\alpha)$, and so $H^-(v,\alpha)=S_G(v,\alpha)\setminus H^+(v,\alpha)\subseteq B_G(x,D_n)$, as required.
\end{proof}

For each $k\geq 0$, let $\mathdefine{L_k}\coloneqq \set{v\in V(G): \mathdefine{\delta_n}+k \mathdefine{\Delta_n} \leq \dist_G(\pi, v) < \delta_n+(k+1)\Delta_n}$.
For each component $C$ of $G[L_k]$, the \define{bottom} of $C$ is $\mathdefine{\bot(C)}\coloneqq S_G(\pi,\delta_n+k\Delta_n)\cap V(C)$. We say that $C$ is \define{full} if $\dist_G(\pi,v) = \delta_n+(k+1)\Delta_n-1$ for some $v\in V(C)$, otherwise it is \define{tiny}. Let \define{$\full(k)$} be the set of vertices in a full component of $G[L_k]$, and let \define{$\tiny(k)$} be the set of vertices in a tiny component of $G[L_k]$. These definitions are summarised in \Cref{fig:layers}.

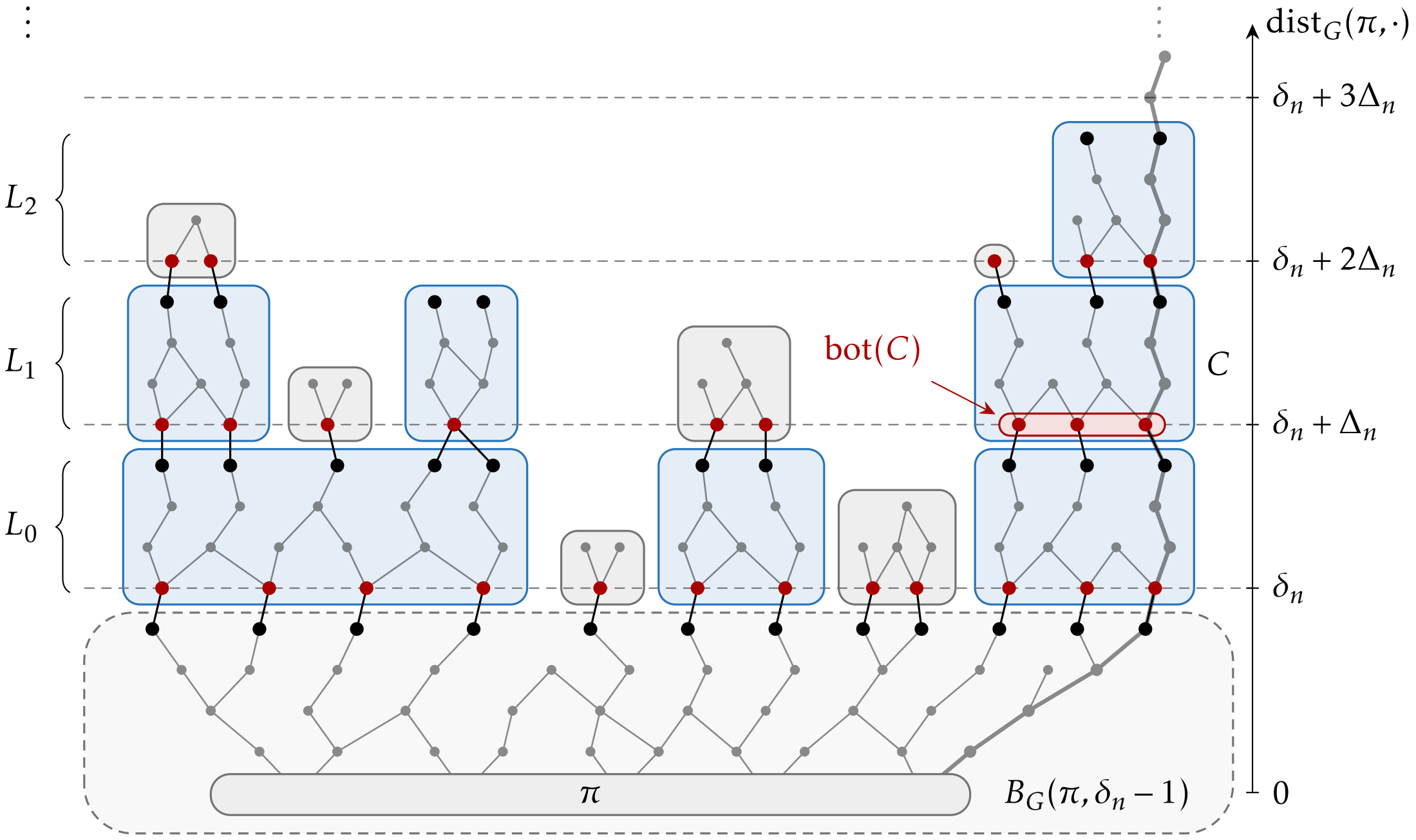
\begin{figure}[h]
    \centering
    \begin{tikzpicture}[y=0.42cm]

        \draw[ball, rounded corners=0.5cm] (0,-1) rectangle (11.8,4.4);
        \node at (10.4,-0.05) {$B_G(\pi,\delta_n-1)$};

        \foreach \a/\b/\c/\d/\col in {
            0.4/4.55/5/8/figblue, 4.9/5.75/5/6/figgrey, 5.9/7.6/5/8/figblue, 7.75/8.95/5/7/figgrey, 9.15/11.4/5/8/figblue,
            0.45/1.9/9/12/figblue, 2.1/2.95/9/10/figgrey, 3.3/4.45/9/12/figblue, 6.1/7.25/9/11/figgrey, 9.15/11.4/9/12/figblue,
            0.65/1.55/13/14/figgrey, 9.15/9.55/13/13/figgrey, 9.95/11.4/13/16/figblue}
            \draw[region=\col, rounded corners=0.17cm] (\a,\c-0.4) rectangle (\b,\d+0.4);

        \foreach \y in {5,9,13,17} \draw[layer line] (0,\y) -- (12,\y);

        \node at (11.65,10.5) {$C$};
        \draw[region=theme, rounded corners=0.11cm] (9.4,8.73) rectangle (11.1,9.27);
        \node[theme] (bottom) at (8.1,10.8) {$\bot(C)$};
        \draw[->, theme, line width=0.4pt] (bottom) -- (9.36,9.25);

        \begin{scope}[faint]
            \draw[line width=1.2pt] plot coordinates {(8.6,0) (9.1,1) (9.7,2) (10.4,3) (10.9,4) (11,5) (11.15,6) (11,7) (11.1,8)
                (10.9,9) (11.1,10) (10.95,11) (11.05,12) (10.95,13) (11.1,14) (10.95,15) (11.05,16) (10.95,17) (11.1,18)};
            \node at (11.05,19.1) {$\vdots$};
            \draw plot coordinates {(1.3,2) (1,3) (0.7,4)};
            \draw plot coordinates {(1.8,4) (1.7,3) (1.3,2) (1.8,1) (2.2,0) (2.6,1) (3.3,2) (3.6,1) (3.9,0) (4.3,1) (4.4,2) (4.8,3) (5.3,2) (5.2,1) (5.5,0) (5.9,1) (5.3,2) (5.6,3) (5.2,4)};
            \draw plot coordinates {(2.6,1) (2.3,2) (2.6,3) (2.8,4)};
            \draw plot coordinates {(3.3,2) (3.6,3) (4,4)};
            \draw plot coordinates {(5.9,1) (6.2,2) (6.4,3) (6.2,4)};
            \draw plot coordinates {(6.2,2) (6.7,1) (7,0) (7.4,1) (7.9,2)};
            \draw plot coordinates {(6.7,1) (7,2) (7.3,3) (7.1,4)};
            \draw plot coordinates {(8.4,1) (7.9,2) (8.2,3) (8,4)};
            \draw plot coordinates {(8.2,3) (8.6,4)};
            \draw plot coordinates {(8.6,0) (8.4,1) (8.7,2) (9.2,3) (9.4,4)};
            \draw plot coordinates {(9.7,2) (9.9,3)};
            \draw plot coordinates {(10.4,3) (10.2,4)};
            \draw plot coordinates {(0.8,8) (0.9,7) (0.65,6) (0.8,5) (1.3,6) (1.9,5) (2,6) (2.4,7) (2.7,6) (2.9,5) (3.5,6) (4.1,5) (4.3,6) (4,7) (4.2,8)};
            \draw plot coordinates {(1.3,6) (1.6,7) (1.5,8)};
            \draw plot coordinates {(2.4,7) (2.6,8)};
            \draw plot coordinates {(3.5,6) (3.3,7) (3.6,8)};
            \draw plot coordinates {(5.15,6) (5.3,5) (5.5,6)};
            \draw plot coordinates {(6.4,7) (6.15,6) (6.3,5) (6.75,6) (7.2,5) (7.35,6) (7.1,7) (7,8)};
            \draw plot coordinates {(6.75,6) (6.4,7) (6.35,8)};
            \draw plot coordinates {(8,6) (8.1,5) (8.35,6) (8.45,7) (8.7,6) (8.55,5) (8.35,6)};
            \draw plot coordinates {(9.9,6) (9.5,5) (9.4,6) (9.6,7) (9.5,8)};
            \draw plot coordinates {(11,5) (10.6,6) (10.3,5) (9.9,6) (10.2,7) (10.3,8)};
            \draw plot coordinates {(0.9,11) (0.7,10) (0.8,9) (1.2,10) (1.5,9) (1.65,10) (1.5,11) (1.4,12)};
            \draw plot coordinates {(1.2,10) (0.9,11) (0.85,12)};
            \draw plot coordinates {(2.35,10) (2.5,9) (2.7,10)};
            \draw plot coordinates {(3.8,9) (3.55,10) (3.7,11) (4.1,10) (3.8,9)};
            \draw plot coordinates {(4.1,10) (4.2,11)};
            \draw plot coordinates {(3.7,11) (3.6,12)} plot coordinates {(4.2,11) (4.1,12)}; 
            \draw plot coordinates {(6.35,10) (6.5,9) (6.8,10)};
            \draw plot coordinates {(7,9) (6.8,10) (6.6,11)};
            \draw plot coordinates {(10.5,10) (10.2,9) (9.95,10) (9.6,9) (9.4,10) (9.6,11) (9.45,12)};
            \draw plot coordinates {(10.9,9) (10.5,10) (10.3,11) (10.4,12)};
            \draw plot coordinates {(0.9,13) (1.15,14) (1.3,13)};
            \draw plot coordinates {(10.2,14) (10.3,13) (10.6,14)};
            \draw plot coordinates {(10.95,13) (10.6,14) (10.4,15) (10.3,16)};
        \end{scope}

        \foreach \a/\b/\y in {
            0.8/0.7/5, 1.9/1.8/5, 2.9/2.8/5, 4.1/4/5, 5.3/5.2/5, 6.3/6.2/5, 7.2/7.1/5, 8.1/8/5, 8.55/8.6/5, 9.5/9.4/5, 10.3/10.2/5, 11/10.9/5,
            0.8/0.8/9, 1.5/1.5/9, 2.5/2.6/9, 3.8/3.6/9, 3.8/4.2/9, 6.5/6.35/9, 7/7/9, 9.6/9.5/9, 10.2/10.3/9, 10.9/11.1/9,
            0.9/0.85/13, 1.3/1.4/13, 9.35/9.45/13, 10.3/10.4/13, 10.95/11.05/13} {
            \draw (\a,\y) -- (\b,\y-1);
            \node[vertex] at (\b,\y-1) {};
            \node[vertex=theme] at (\a,\y) {};
        }
        \draw[region, rounded corners=0.2cm] (1.3,-0.55) rectangle (9.1,0.45);
        \node at (5.2,-0.05) {$\pi$};
        \foreach \x in {10.3, 11.05} \node[vertex] at (\x,16) {};
        \foreach \x in {3.6, 4.1} \node[vertex] at (\x,12) {}; 

        \foreach \k in {0,1,2} \draw[measure brace] (-0.15,4*\k+4.9) -- node[left=5pt] {$L_{\k}$} (-0.15,4*\k+8.1);
        \node at (-0.57,19.1) {$\vdots$};
        \draw[measure, ->] (12,0) -- (12,18.8) node[right] {$\dist_G(\pi,\cdot)$};
        \foreach \y/\d in {0/0, 5/\delta_n, 9/\delta_n+\Delta_n, 13/\delta_n+2\Delta_n, 17/\delta_n+3\Delta_n}
            \draw[measure, -] (11.94,\y) -- (12.06,\y) node[right] {$\d$};
    \end{tikzpicture}
    \caption{Illustration of definitions.}
    \label{fig:layers}
\end{figure}

\begin{lemma}\label{lem:components-have-bd-weak-diam}
For each $k\geq 0$, every connected subset of $L_k\cup L_{k+1}$ has weak-diameter at most $2e_n=4\Delta_n+4D_n+6$.
\end{lemma}

\begin{proof}
Assume for a contradiction that, for some $k\geq 0$, there exists a connected subset $X$ of $L_k\cup L_{k+1}$ with weak-diameter more than $2e_n$. Let $P=u_0\cdots u_\ell$ be a path in $G[X]$ with $\dist_G(u_0,u_\ell)>2e_n$, such that $\len(P)$ is minimised. Thus $\dist_G(u_0,u_i)\leq 2e_n+1$ for all $i$. Now, consider the minimum $m$ such that $\dist_G(u_0,u_m)\geq\dist_G(u_\ell,u_m)$. It is clear that such an $m$ exists and that $m>0$. The triangle inequality yields $\dist_G(u_\ell,u_m)+1\geq \dist_G(u_\ell,u_{m-1})$ and $\dist_G(u_0,u_{m-1})+1 \geq \dist_G(u_0,u_m)$, which combine to give
\[\dist_G(u_\ell,u_m)+1\geq\dist_G(u_0,u_m)\geq\dist_G(u_\ell,u_m)\]
by the choice of $m$. Let $\alpha\coloneqq \dist_G(u_\ell,u_m)$.

Let $x$ be the vertex on a shortest $(u_0,u_m)$-path in $G$ with $\dist_G(x,u_m)=\alpha$. Since each $y\in \set{x,u_\ell}$ has distance at most $1$ from a vertex in $L_k\cup L_{k+1}$, we have $\dist_G(\pi,y)\geq \delta_n+k\Delta_n-1$.
Moreover, since $2\alpha+1\geq \dist_G(u_0,u_m)+\dist_G(u_\ell,u_m) \geq \dist_G(u_0,u_\ell) > 2e_n$, we have $\alpha \geq e_n>2\Delta_n+2D_n$. Then 
\[\dist_G(\pi,y)\geq \delta_n+k\Delta_n-1 > (\delta_n+(k+2)\Delta_n-1)-\alpha+2D_n \geq \dist_G(\pi,u_m)-\alpha+2D_n,\]
where the last inequality follows from $u_m\in L_k\cup L_{k+1}$. Consequently, $\set{x,u_\ell}\subseteq H^+(u_m,\alpha)$. 
Now, since $\alpha\leq \dist_G(u_0,u_m)\leq 2e_n+1\leq t_n$
and $\dist_G(\pi,u_m)\geq \delta_n+k\Delta_n\geq \delta_n>t_n\geq \alpha$,
\cref{lem:balls-in-a-sphere}\ref{item:balls-in-a-sphere:upper} implies that $H^+(u_m,\alpha)$ has weak-radius at most $D_n$. Then $2D_n \geq \dist_G(x,u_\ell)\geq \dist_G(u_0,u_\ell)-1\geq 2e_n= 4\Delta_n+4D_n+6$, a contradiction.
\end{proof}

\begin{lemma}\label{lem:full-components-are-far-at-the-bottom}
If $X$ and $Y$ are full components of $G[L_k]$ with $\dist_G(\bot(X), \bot(Y))\leq d_n$, then $X=Y$.
\end{lemma}

\begin{proof}
Suppose there exist $x\in \bot(X)$ and $y\in \bot(Y)$ such that $\dist_G(x,y)\leq d_n$. We show that $X\cap Y\not=\emptyset$, which implies that $X=Y$. 

Since $x$ is at the bottom of $X$, there exists $x'\in X$ with $\dist_G(\pi,x')=\dist_G(\pi,x)+\frac{1}{2}\Delta_n$. Similarly, there exists $y'\in Y$ with $\dist_G(\pi,y')=\dist_G(\pi,y)+\frac{1}{2}\Delta_n$. Since $\dist_G(\pi,x)\geq\delta_n\geq \Delta_n$, there exists a vertex $v$ that lies on a shortest $(\pi,x)$-path (in $G$) such that $\dist_G(v,x)=\Delta_n$. 
Define $\alpha\coloneqq  \min\set{\dist_G(v,x'), \dist_G(v,y')}$. Then
\[\textstyle \alpha \geq\frac{3}{2}\Delta_n>2D_n.\]
By \cref{lem:components-have-bd-weak-diam}, $\alpha \leq \dist_G(v,x') \leq \dist_G(v,x)+\dist_G(x,x')\leq  \Delta_n+2e_n=t_n$. Furthermore, $\dist_G(\pi,v)=\dist_G(\pi,x)-\dist_G(v,x) \geq \delta_n-\Delta_n > t_n \geq\alpha$. Therefore, by \cref{lem:balls-in-a-sphere}\ref{item:balls-in-a-sphere:upper}, $H^+(v,\alpha)$ has weak-radius at most $D_n$, hence, weak-diameter at most $2D_n<\frac{1}{2}\Delta_n$.

Write $\set{p,q} \coloneqq  \set{x,y}$ such that $\alpha=\dist_G(v,p')\leq \dist_G(v,q')$. Write $\set{P,Q}\coloneqq \set{X,Y}$ such that $p\in P$ and $q\in Q$. Then $p'\in S_G(v,\alpha)$ and $\dist_G(\pi,p')\geq \dist_G(\pi,v)>\dist_G(\pi,v)-\alpha+2D_n$, which implies that $p'\in H^+(v,\alpha)$. Next, since $\Delta_n>2d_n$,
\[\textstyle \dist_G(v,q)\leq \dist_G(v,x)+\dist_G(x,q)\leq \Delta_n+d_n<\frac{3}{2}\Delta_n \leq\alpha \leq \dist_G(v,q').\]
Consequently, there exists $z\in Q$ such that $\dist_G(v,z)=\alpha$. Then $z\in S_G(v,\alpha)$ and $\dist_G(\pi,z)\geq \dist_G(\pi,v)>\dist_G(\pi,v)-\alpha+2D_n$, which implies that $z\in H^+(v,\alpha)$. Therefore, since $\set{p',z} \subseteq H^+(v,\alpha)$, $\dist_G(p',z)\leq 2D_n<\frac{1}{2}\Delta_n$, so 
$z\in B_G(p', 2D_n) \subseteq P$. Hence $X\cap Y=P\cap Q \supseteq \set{z} \not=\emptyset$, which implies that $X=Y$.
\end{proof}

\begin{lemma}\label{lem:below-full-components}
If $X$ and $Y$ are full components of $G[L_k]$, and $Z$ is a full component of $G[L_{k+1}]$ with $\dist_G(N_G(X)\cap \bot(Z), N_G(Y)\cap \bot(Z))\leq d_n$, then $X=Y$.
\end{lemma}

\begin{proof}
Suppose there exist $x\in N_G(X)\cap \bot(Z)$ and $y\in N_G(Y)\cap \bot(Z)$ such that $\dist_G(x,y)\leq d_n$. We show that $X\cap Y\not=\emptyset$, which implies that $X=Y$. 

By letting $\alpha\coloneqq \frac{1}{2}\Delta_n$, we have
\[4D_n< \alpha\leq t_n.\] 
Moreover, since $x\in V(Z)\subseteq  L_{k+1}$, $\dist_G(\pi,x)\geq \delta_n+(k+1)\Delta_n>\frac{1}{2}\Delta_n=\alpha$. Therefore, by letting $P$ be a path in $Z$ between $x$ and a vertex $z\in V(Z)$ with $\dist_G(\pi,z)=\dist_G(\pi,x)+\alpha$, it follows that $P$ has a vertex $w\in S_G(x,\alpha)$. Thus $\dist_G(\pi,w)\geq \dist_G(\pi,x)>\dist_G(\pi,x)-\alpha+4D_n$. Then, by \cref{lem:balls-in-a-sphere}\ref{item:balls-in-a-sphere:lower}, $H^-(x,\alpha)$ has weak-radius at most $D_n$, hence, weak-diameter at most $2D_n$.

Let $x'\in V(X)$ be the vertex on a shortest $(\pi,x)$-path in $G$ such that $\dist_G(x',x)=\alpha$. Similarly, let $y'\in V(Y)$ be the vertex on a shortest $(\pi,y)$-path in $G$ such that $\dist_G(y',y)=\alpha$. Since $\dist_G(\pi,x')=\dist_G(\pi,x)-\alpha\leq \dist_G(\pi,x)-\alpha+2D_n$, $x'\in H^-(x,\alpha)$. 
Next, since $x,y\in \bot(Z)$, $\dist_G(\pi,y)=\dist_G(\pi,x)$, and so $\dist_G(\pi,y')=\dist_G(\pi,y)-\alpha=\dist_G(\pi,x)-\alpha$. Thus, $\dist_G(x,y')\geq \alpha$. On the other hand, $\dist_G(x,y')\leq \dist_G(x,y)+\dist_G(y,y')\leq d_n+\alpha$. Therefore, by letting $Q$ be a shortest $(x,y')$-path in $G$, we find that $Q$ has a vertex $q\in S_G(x,\alpha)$ such that $\dist_G(y',q)\leq d_n$. Thus,
\[\dist_G(\pi,q)\leq \dist_G(\pi,y')+\dist_G(y',q) \leq (\dist_G(\pi,x)-\alpha)+d_n\leq \dist_G(\pi,x)-\alpha+2D_n,\]
where the last inequality follows from $d_n\leq D_n$. Hence, $q\in H^-(x,\alpha)$. Therefore, since $\set{x',q}\subseteq H^-(x,\alpha)$, $\dist_G(x',q)\leq 2D_n$, we have
\[\textstyle \dist_G(x',y')\leq \dist_G(x',q)+\dist_G(q,y')\leq 2D_n+d_n\leq 3D_n<\alpha=\frac{1}{2}\Delta_n.\]
It follows that $y'\in B_G(x',3D_n)\subseteq X$. Hence $X\cap Y\supseteq \set{y'} \not=\emptyset$, which implies that $X=Y$.
\end{proof}

For each $k\geq 0$, let $\mathdefine{\mathscr{P}_k}$ be the set of vertex sets of components of $G[\full(k)\cup \tiny(k+1)]$.

\begin{lemma}\label{lem:path-between-layers}
If $P$ is a path in $G[\bigcup\bigcup_{k\geq0}\mathscr{P}_k]$ with length at most $d_n$, then there exists $X,Y\in \bigcup_{k\geq0}\mathscr{P}_k$ such that $V(P)\subseteq X\cup Y$. 
\end{lemma}

\begin{proof}
Let $k\geq 0$ be minimum such that $P$ intersects $\full(k)\cup \tiny(k+1)$. Observe that the only components of $G[L_k]$ that $P$ intersects are its full components.

Note that, if $V(P)\subseteq \full(k)\cup \tiny(k+1)$, then $P$ lies in some component of $G[\full(k)\cup \tiny(k+1)]$, hence $P$ lies in some part of $\mathscr{P}_k$, which implies the outcome of the lemma. Thus, we may assume that $P$ intersects $\full(k+1)$. Since the tiny components of $G[L_{k+1}]$ are only adjacent to full components of $G[L_k]$, it follows that $P$ has an edge between $\full(k)$ and $\full(k+1)$. In particular, $P$ intersects a full component of $G[L_k]$ and a full component of $G[L_{k+1}]$. Moreover, since $P$ has a vertex in $L_k$ and $d_n<\Delta_n$, we find that $P$ is disjoint from $L_{k+2}$. Thus $V(P) \subseteq \full(k)\cup \tiny(k+1) \cup \full(k+1)$.

Let $\mathscr{F}$ be the set of full components of $G[L_k]$ that intersect $P$, which is non-empty as argued above. Let $\mathscr{C}$ be the set of components (full or tiny) of $G[L_{k+1}]$ that intersect $P$. As argued above, $\mathscr{C}$ contains at least one full component of $G[L_{k+1}$]. Note that $G'\coloneqq G[V(\bigcup\mathscr{F}\cup \bigcup \mathscr{C})]$ is a connected subgraph of $G$ that contains $P$.

Since $P$ is disjoint from $L_{k+2}$, we have $V(P)\cap \bot(C)\not=\emptyset$ for each $C\in \mathscr{C}$. Therefore, by \cref{lem:full-components-are-far-at-the-bottom}, $P$ intersects at most one full component of $G[L_{k+1}]$. Consequently, $\mathscr{C}$ contains exactly one full component, say $F$, of $G[L_{k+1}]$.

Assume for a contradiction that $G'-V(F)=G[V(\bigcup\mathscr{F}\cup \bigcup \mathscr{C}\setminus \set{F})]$ is not connected. Let $C_1$ and $C_2$ be distinct components of $G'-V(F)$. 
Since $P$ intersects $C_1, C_2$ and $F$, for each $i\in [2]$ there exists $u_i\in V(P)\cap V(C_i)$ and $v_i\in V(P)\cap V(F)$ such that $u_iv_i\in E(G)$. Since $\mathscr{C}$ is a set of components of $G[L_{k+1}]$, the only members of $\mathscr{F}\cup \bigcup \mathscr{C}\setminus \set{F}$ that may be adjacent to $F$ are those in $\mathscr{F}$. Consequently, for each $i\in [2]$, there exists $C_i'\in \mathscr{F}$ such that $u_i\in V(C_i')$. Moreover $\set{v_1,v_2}\subseteq V(P)\cap \bot(F)$; see \Cref{fig:path-between-layers}. Therefore, $V(P)\cap N_G(C_i')\cap \bot(F)\supseteq \set{v_i}\not=\emptyset$ for each $i\in [2]$, so $\dist_G(N_G(C_1')\cap \bot(F), N_G(C_2')\cap \bot(F))\leq d_n$. Then, by \cref{lem:below-full-components}, $C_1'=C_2'$, which contradicts $C_1$ and $C_2$ being vertex-disjoint. Hence $G'-V(F)$ is connected.

Since $G'-V(F) \subseteq G[\full(k)\cup\tiny(k+1)]$, there exists a part $X$ of $\mathscr{P}_k$ that contains $G'-V(F)$. Furthermore, by letting $Y$ be the part of $\mathscr{P}_{k+1}$ that contains $F$, we find that $V(P)\subseteq X\cup Y$, as required.
\end{proof}

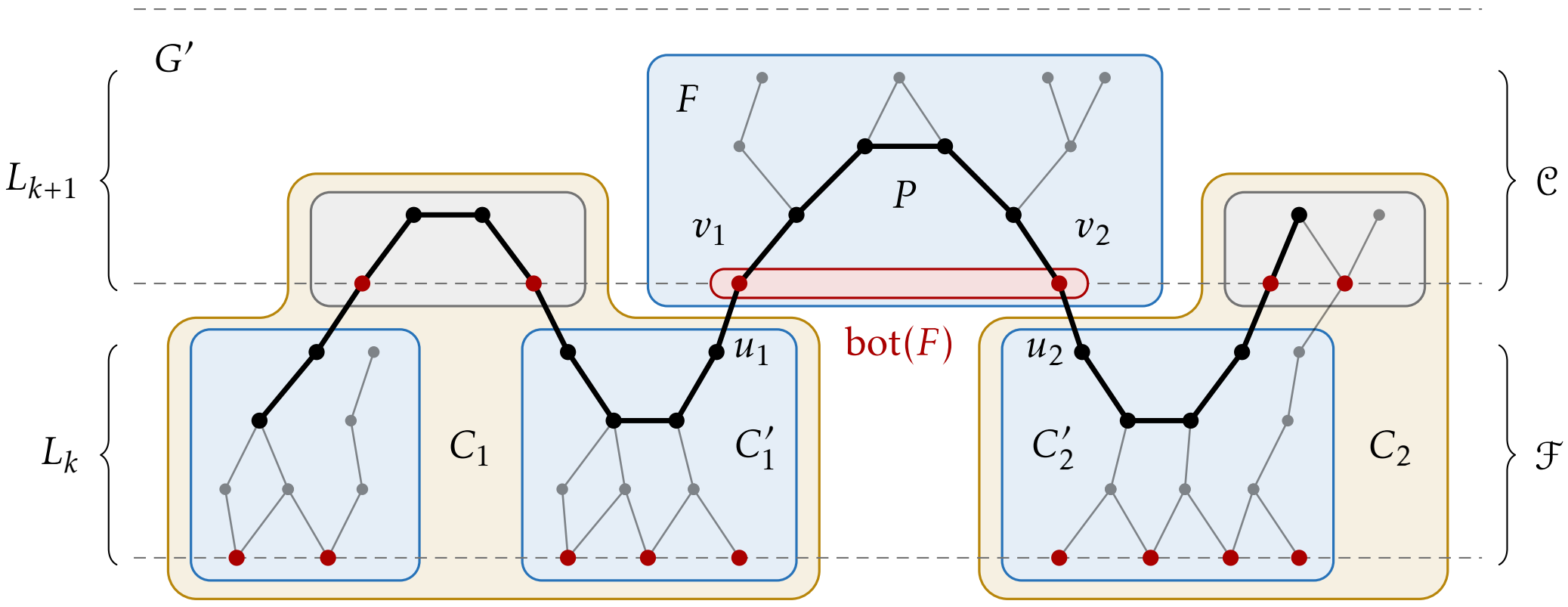
\begin{figure}[h]
    \centering
    \begin{tikzpicture}[y=0.6cm]

        \draw[region=DarkGoldenrod, rounded corners=0.25cm] (0.3,-0.6) -- (6,-0.6) -- (6,3.5) -- (4.15,3.5) -- (4.15,5.6) -- (1.35,5.6) -- (1.35,3.5) -- (0.3,3.5) -- cycle;
        \draw[region=DarkGoldenrod, rounded corners=0.25cm] (7.4,-0.6) -- (11.5,-0.6) -- (11.5,5.6) -- (9.35,5.6) -- (9.35,3.5) -- (7.4,3.5) -- cycle;

        \foreach \a/\b/\c/\d/\col in {
            0.5/2.5/0/3/figblue, 3.4/5.8/0/3/figblue, 7.6/10.5/0/3/figblue,
            1.55/3.95/4/5/figgrey, 4.5/9/4/7/figblue, 9.55/11.3/4/5/figgrey}
            \draw[region=\col, rounded corners=0.17cm] (\a,\c-0.33) rectangle (\b,\d+0.33);

        \foreach \y in {0,4,8} \draw[layer line] (0,\y) -- (11.8,\y);

        \draw[region=theme, rounded corners=0.12cm] (5.05,3.79) rectangle (8.35,4.21);
        \node[theme] at (6.7,3.1) {$\bot(F)$};

        \begin{scope}[faint]
            \draw plot coordinates {(1.1,2) (0.8,1) (0.9,0) (1.35,1) (1.7,0) (2,1) (1.9,2) (2.1,3)};
            \draw plot coordinates {(1.35,1) (1.1,2)};
            \draw plot coordinates {(4.2,2) (3.75,1) (3.8,0) (4.3,1) (4.5,0) (4.9,1) (5.3,0)};
            \draw plot coordinates {(4.3,1) (4.2,2)};
            \draw plot coordinates {(4.9,1) (4.75,2)};
            \draw plot coordinates {(8.1,0) (8.55,1) (8.9,0) (9.2,1) (9.6,0) (9.8,1) (10.2,0)};
            \draw plot coordinates {(8.55,1) (8.7,2)};
            \draw plot coordinates {(9.2,1) (9.25,2)};
            \draw plot coordinates {(9.8,1) (10.1,2) (10.2,3) (10.6,4) (10.2,5)};
            \draw plot coordinates {(10.6,4) (10.9,5)};
            \draw plot coordinates {(5.8,5) (5.3,6) (5.5,7)};
            \draw plot coordinates {(6.4,6) (6.7,7) (7.1,6)};
            \draw plot coordinates {(7.7,5) (8.2,6) (8,7)};
            \draw plot coordinates {(8.2,6) (8.5,7)};
        \end{scope}

        \draw[highlight=black] (1.1,2) -- (1.6,3) -- (2,4) -- (2.45,5) -- (3.05,5) -- (3.5,4) -- (3.8,3) -- (4.2,2) -- (4.75,2) -- (5.1,3)
            -- (5.3,4) -- (5.8,5) -- (6.4,6) -- (7.1,6) -- (7.7,5) -- (8.1,4) -- (8.3,3) -- (8.7,2) -- (9.25,2) -- (9.7,3) -- (9.95,4) -- (10.2,5);
        \foreach \x/\y in {1.1/2, 1.6/3, 2.45/5, 3.05/5, 3.8/3, 4.2/2, 4.75/2, 5.1/3, 5.8/5, 6.4/6, 7.1/6, 7.7/5, 8.3/3, 8.7/2, 9.25/2, 9.7/3, 10.2/5}
            \node[vertex] at (\x,\y) {};
        \foreach \x/\y in {0.9/0, 1.7/0, 3.8/0, 4.5/0, 5.3/0, 8.1/0, 8.9/0, 9.6/0, 10.2/0, 2/4, 3.5/4, 5.3/4, 8.1/4, 9.95/4, 10.6/4}
            \node[vertex=theme] at (\x,\y) {};

        \node at (0.35,7.3) {$G'$};
        \node[right] at (5.1,3) {$u_1$};
        \node[left] at (8.3,3) {$u_2$};
        \node at (5.05,4.75) {$v_1$};
        \node at (8.4,4.75) {$v_2$};
        \node at (6.75,5.3) {$P$};
        \node at (4.85,6.7) {$F$};
        \node at (5.45,1.6) {$C_1'$};
        \node at (8.05,1.6) {$C_2'$};
        \node at (2.95,1.6) {$C_1$};
        \node at (11,1.6) {$C_2$};

        \draw[measure brace] (-0.15,-0.1) -- node[left=5pt] {$L_k$} (-0.15,3.1);
        \draw[measure brace] (-0.15,3.9) -- node[left=5pt] {$L_{k+1}$} (-0.15,7.1);
        \draw[measure brace] (11.95,3.1) -- node[right=5pt] {$\mathscr{F}$} (11.95,-0.1);
        \draw[measure brace] (11.95,7.1) -- node[right=5pt] {$\mathscr{C}$} (11.95,3.9);
    \end{tikzpicture}
    \caption{The graph $G'$ from the proof of \cref{lem:path-between-layers}.}
    \label{fig:path-between-layers}
\end{figure}

Let $\mathdefine{B} \coloneqq  B_G(\pi, \delta_n-1) \cup L_0 \cup \tiny(1)$ and $\mathdefine{B^-} \coloneqq  B_G(\pi, \delta_n-1) \cup \tiny(0)$.

The following lemma is the base case of the induction.

\begin{lemma}\label{lem:G[B]-when-n=h}
If $n=h$, then $G$ has a $(d_h,R_h)$-coarsifier.
\end{lemma}

\begin{proof}
We start with the following claim:

\begin{claim}\label{clm:equiv-relation}
If there exists $x,y\in \pi$ with $2r_h<\dist_G(x,y)\leq 2(s_h-2r_h)$, then $G$ contains a $U$-avoiding subdivision of $T_h$ with weak-radius at most $s_h$.
\end{claim}

\begin{subproof}
Since $x$ and $y$ are distinct elements of $\pi$, $|\pi|\geq 2$, and so $\pi$ is the set of $(h,r_h,U)$-rich vertices of $G$.

Let $X$ be an $(x,h,r_h,U)$-spike and let $Y$ be a $(y,h,r_h,U)$-spike. By definition of spikes, $V(X)\subseteq B_G(x,r_h)$ and $V(Y)\subseteq B_G(y,r_h)$, hence $X$ and $Y$ are vertex-disjoint. Therefore, by letting $P$ be a shortest $(V(X),V(Y))$-path in $G$, we find a subdivision $S$ of $T_h$ in $X\cup P\cup Y$ such that $\ell(S)\subseteq \ell(X)\cup \ell(Y)$; see \Cref{fig:equiv-relation}. Hence $S$ is $U$-avoiding. Furthermore, by letting $v$ be a centre vertex of $P$, $X\cup P\cup Y \subseteq G[B_G(v,\ceil{\len(P)/2}+2r_h)]$. Finally, since $\len(P)\leq \dist_G(V(X),V(Y)) \leq \dist_G(x,y)\leq 2(s_h-2r_h)$, we have $S\subseteq X\cup P\cup Y \subseteq G[B_G(v,s_h)]$.
\end{subproof}

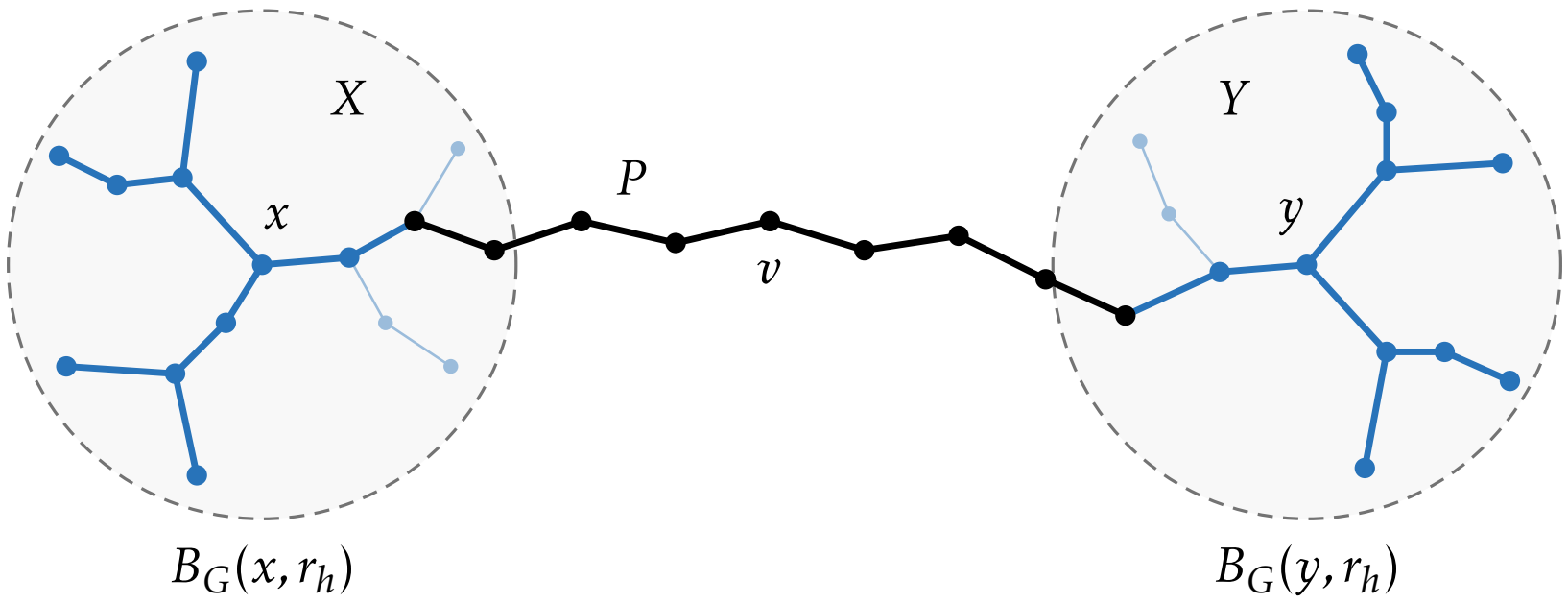
\begin{figure}[h]
    \centering
    \begin{tikzpicture}
        \draw[ball] (0,0) circle (1.75);
        \draw[ball] (7.2,0) circle (1.75);
        \node at (0,-2.1) {$B_G(x,r_h)$};
        \node at (7.2,-2.1) {$B_G(y,r_h)$};

        \begin{scope}[faint]
            \draw[figblue] plot coordinates {(1.05,0.3) (1.35,0.8)};
            \draw[figblue] plot coordinates {(0.6,0.05) (0.85,-0.4) (1.3,-0.7)};
            \draw[figblue] plot coordinates {(6.6,-0.05) (6.25,0.35) (6.05,0.85)};
        \end{scope}

        \draw[highlight=figblue] (1.05,0.3) -- (0.6,0.05) -- (0,0) -- (-0.55,0.6) -- (-1,0.55) -- (-1.4,0.75) (-0.55,0.6) -- (-0.45,1.4)
            (0,0) -- (-0.25,-0.4) -- (-0.6,-0.75) -- (-1.35,-0.7) (-0.6,-0.75) -- (-0.45,-1.45);
        \draw[highlight=figblue] (5.95,-0.35) -- (6.6,-0.05) -- (7.2,0) -- (7.75,0.65) -- (8.55,0.7) (7.75,0.65) -- (7.75,1.05) -- (7.55,1.45)
            (7.2,0) -- (7.75,-0.6) -- (8.15,-0.6) -- (8.6,-0.8) (7.75,-0.6) -- (7.6,-1.4);
        \foreach \x/\y in {0.6/0.05, 0/0, -0.55/0.6, -1/0.55, -1.4/0.75, -0.45/1.4, -0.25/-0.4, -0.6/-0.75, -1.35/-0.7, -0.45/-1.45,
            6.6/-0.05, 7.2/0, 7.75/0.65, 8.55/0.7, 7.75/1.05, 7.55/1.45, 7.75/-0.6, 8.15/-0.6, 8.6/-0.8, 7.6/-1.4}
            \node[vertex=figblue] at (\x,\y) {};

        \draw[highlight=black] (1.05,0.3) -- (1.6,0.1) -- (2.2,0.3) -- (2.85,0.15) -- (3.5,0.3) -- (4.15,0.1) -- (4.8,0.2) -- (5.4,-0.1) -- (5.95,-0.35);
        \foreach \x/\y in {1.05/0.3, 1.6/0.1, 2.2/0.3, 2.85/0.15, 3.5/0.3, 4.15/0.1, 4.8/0.2, 5.4/-0.1, 5.95/-0.35}
            \node[vertex] at (\x,\y) {};

        \node at (0.1,0.33) {$x$};
        \node at (7.1,0.33) {$y$};
        \node at (0.6,1.15) {$X$};
        \node at (6.7,1.15) {$Y$};
        \node at (2.55,0.6) {$P$};
        \node at (3.5,-0.05) {$v$};
    \end{tikzpicture}
    \caption{The $U$-avoiding subdivision of $T_h$ in the proof of \cref{clm:equiv-relation}.}
    \label{fig:equiv-relation}
\end{figure}

For each pair $u,w\in \pi$, write \define{$u\sim w$} if and only if $\dist_G(u,w)\leq 2r_h$. We show that $\sim$ defines an equivalence relation on $\pi$. Indeed, reflexivity and symmetry hold trivially. To see that transitivity holds, observe that if $u\sim w$ and $w\sim v$, then $\dist_G(u,v)\leq \dist_G(u,w)+\dist_G(w,v)\leq 4r_h\leq 2(s_h-2r_h)$ since $s_h\geq 4r_h$. Then, since $G$ is $(h,s_h,U)$-clean, \cref{clm:equiv-relation} implies that $\dist_G(u,v)\leq 2r_h$, hence $u\sim v$. 

Let $\mathdefine{\set{\pi_\alpha}_\alpha}\coloneqq \pi/{\sim}$ be the set of equivalence classes of $\pi$. Note that each class of $\pi$ has weak-diameter at most $2r_h$, and distinct classes are at distance more than $2(s_h-2r_h)$.

Let $\mathdefine{\mathscr{P}^-}$ be the set of vertex sets of components of $G[B^-]$.

\begin{claim}\label{clm:parts-of-P^-}
Each part of $\mathscr{P}^-$ consists of some $B_G(\pi_\alpha,\delta_h-1)$ along with the tiny components of $G[L_0]$ that are adjacent to it.
\end{claim}

\begin{subproof}
Firstly, we show that each $\pi_\alpha$ lies in a single component in $G[B^-]$. To see this, note that since $\pi_\alpha$ has weak-diameter at most $2r_h$ in $G$, a shortest path $P$ between two vertices of $\pi_\alpha$ has length at most $2r_h$. Since both endpoints of $P$ lie in $\pi_\alpha$, $V(P)\subseteq B_G(\pi_\alpha,r_h)$. Therefore, since $r_h\leq \delta_h-1$, $V(P)\subseteq B_G(\pi_\alpha,\delta_h-1)\subseteq B^-$. Hence, each $\pi_\alpha$ lies in a single component of $G[B^-]$.

Next, consider any two distinct classes $\pi_\alpha$ and $\pi_\beta$ of $\pi$. Note that $B_G(\pi_\alpha,\delta_h-1)$ and $B_G(\pi_\beta,\delta_h-1)$ are disjoint and anti-complete, otherwise $\dist_G(\pi_\alpha,\pi_\beta)\leq 2\delta_h\leq 2(s_h-2r_h)$, which implies $\pi_\alpha=\pi_\beta$, a contradiction. Moreover, recall that $B_G(\pi,\delta_h-1)$ and $\tiny(0)$ are disjoint. Therefore, since $B^-=B_G(\pi,\delta_h-1)\cup \tiny(0)$, each component of $G[B^-]$ is a union of radius-$(\delta_h-1)$ balls around some classes of $\pi$ along with the tiny components of $G[L_0]$ that are adjacent to them. It remains to show that this union contains the radius-$(\delta_h-1)$ ball around precisely one class of $\pi$. To show this, it suffices to prove that each tiny component $C$ of $G[L_0]$ is not adjacent to $B_G(\pi_\alpha,\delta_h-1)$ and $B_G(\pi_\beta,\delta_h-1)$ for distinct classes $\pi_\alpha$ and $\pi_\beta$. If $C$ were adjacent to both, then, since $C$ has weak-diameter at most $2e_h$ by \cref{lem:components-have-bd-weak-diam}, $\dist_G(\pi_\alpha,\pi_\beta)\leq \delta_h+2e_h+\delta_h\leq 2(s_h-2r_h)$, a contradiction.
\end{subproof}

\begin{figure}[h]
    \centering
    \begin{tikzpicture}[y=0.46cm]
        \begin{scope}[rounded corners=0.2cm]
            \draw[region=DarkOrchid] (0,-0.9) -- (3.9,-0.9) -- (3.9,5.42) -- (2.85,5.42) -- (2.85,3.42) -- (0,3.42) -- cycle;
            \draw[region=DarkOrchid] (4.25,-0.9) -- (12.05,-0.9) -- (12.05,3.42) -- (8.1,3.42) -- (8.1,5.42) -- (6.85,5.42) -- (6.85,3.42) -- (4.25,3.42) -- cycle;
            \draw[region=DarkGoldenrod] (0.15,3.58) rectangle (2.7,6.42);
            \draw[region=DarkGoldenrod] (4.4,3.58) rectangle (6.7,6.42);
            \draw[region=DarkGoldenrod] (8.25,3.58) -- (11.9,3.58) -- (11.9,6.42) -- (9.5,6.42) -- (9.5,8.42) -- (8.25,8.42) -- cycle;
            \draw[region=DarkGoldenrod] (0.15,6.58) -- (2.7,6.58) -- (2.7,9.58) -- (4.4,9.58) -- (4.4,6.58) -- (6.7,6.58) -- (6.7,9.42)
                -- (5.25,9.42) -- (5.25,11.42) -- (1.85,11.42) -- (1.85,9.42) -- (0.15,9.42) -- cycle;
            \draw[region=DarkGoldenrod] (9.65,6.58) -- (11.9,6.58) -- (11.9,9.42) -- (10.5,9.42) -- (10.5,10.42) -- (9.65,10.42) -- cycle;
            \draw[region=DarkGoldenrod] (10.65,9.58) rectangle (11.9,14.42);
        \end{scope}

        \foreach \a/\b/\x/\y/\name in {0.15/3.75/1.95/0.85/\alpha, 4.4/11.9/8.15/1.6/\beta} {
            \draw[ball, fill=none, rounded corners=0.2cm] (\a,-0.75) rectangle (\b,3.27);
            \draw[region, rounded corners=0.17cm] (\x-\y,-0.45) rectangle (\x+\y,0.55);
            \node[anchor=base] at (\x,0) {$\pi_{\name}$};
            \node[anchor=base] at (\x,1.5) {$B_G(\pi_{\name},\delta_h-1)$};
        }

        \foreach \a/\b/\c/\d/\col in {
            0.35/2.5/4/6/figblue, 3.05/3.7/4/5/figgrey, 4.6/6.5/4/6/figblue, 7.05/7.9/4/5/figgrey, 8.45/11.7/4/6/figblue,
            0.35/2.5/7/9/figblue, 4.6/6.5/7/9/figblue, 8.45/9.3/7/8/figgrey, 9.85/11.7/7/9/figblue,
            2.05/5.05/10/11/figgrey, 9.85/10.3/10/10/figgrey, 10.85/11.7/10/12/figblue,
            10.95/11.6/13/14/figgrey}
            \draw[region=\col, rounded corners=0.13cm] (\a,\c-0.27) rectangle (\b,\d+0.27);
        \foreach \y in {4,7,10,13,16} \draw[layer line] (-0.1,\y) -- (12.15,\y);

        \foreach \a/\b/\y in {
            0.95/0.85/4, 1.95/2.05/4, 3.38/3.38/4, 5.1/5/4, 6/6.1/4, 7.48/7.48/4, 9/8.9/4, 10.1/10.1/4, 11.2/11.3/4,
            0.95/1.05/7, 1.95/1.85/7, 5.1/5.2/7, 6/5.9/7, 8.88/8.88/7, 10.4/10.5/7, 11.2/11.1/7,
            2.35/2.25/10, 4.75/4.85/10, 10.08/10.08/10, 11.28/11.28/10, 11.28/11.28/13} {
            \draw (\a,\y) -- (\b,\y-1);
            \node[vertex] at (\b,\y-1) {};
            \node[vertex=theme] at (\a,\y) {};
        }

        \foreach \k in {0,1,2,3} \draw[measure brace] (-0.25,3*\k+3.9) -- node[left=5pt] {$L_{\k}$} (-0.25,3*\k+6.1);
        \node at (-0.68,17.4) {$\vdots$};
        \node[right] at (12.15,1.35) {$\in\mathscr{P}^-$};
        \node[right] at (12.15,5) {$\in\mathscr{P}_0$};
        \node[right] at (6.7,8) {$\in\mathscr{P}_1$};
        \node[right] at (12.15,8) {$\in\mathscr{P}_1$};
        \node[right] at (12.15,11) {$\in\mathscr{P}_2$};
    \end{tikzpicture}
    \caption{The connected partition $\mathscr{P}$ of $G$ from the proof of \cref{lem:G[B]-when-n=h}.} 
    \label{fig:P-base-case}
\end{figure}
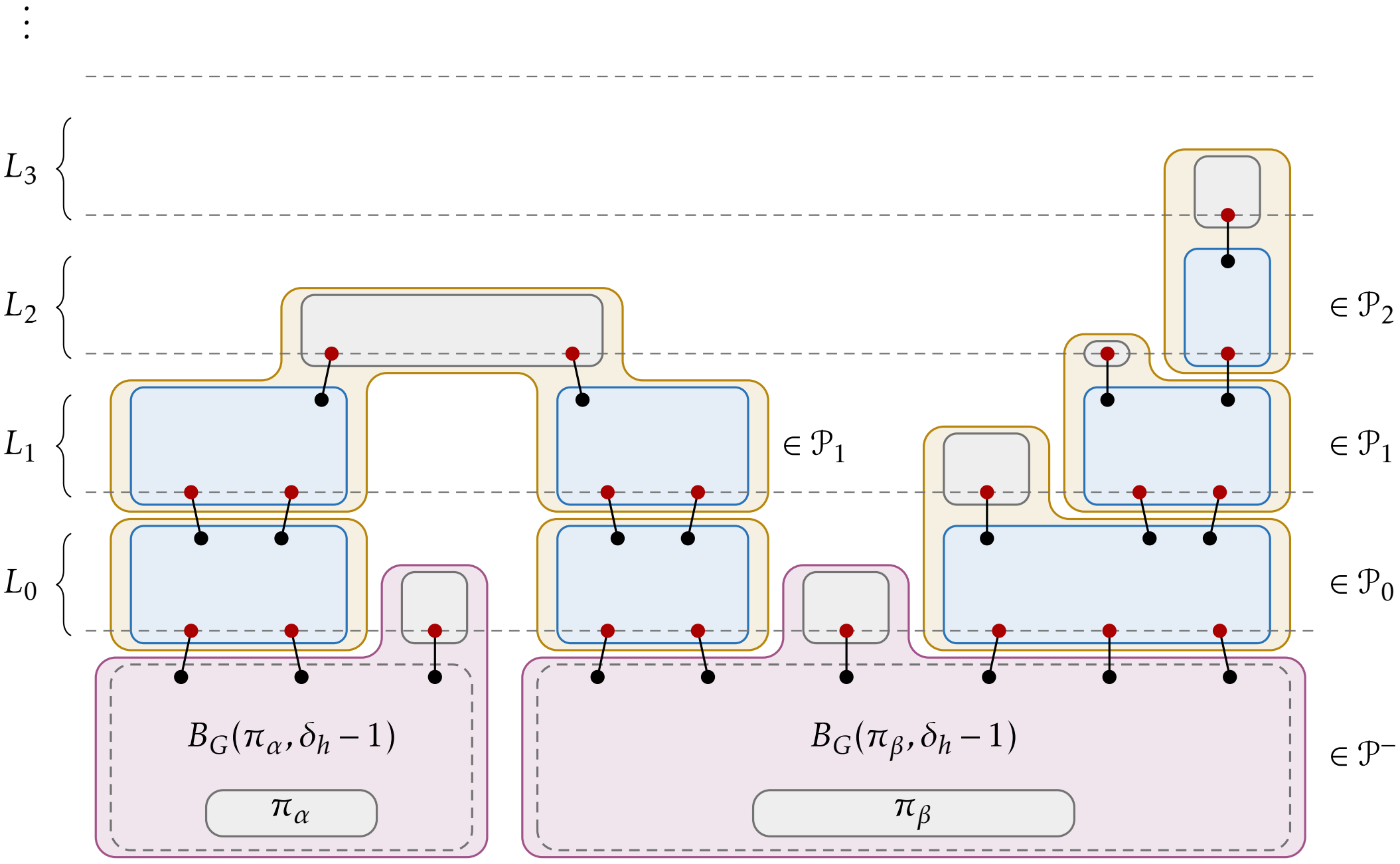

As illustrated in \Cref{fig:P-base-case}, $\mathdefine{\mathscr{P}}\coloneqq \mathscr{P}^-\cup \bigcup_{k\geq 0}\mathscr{P}_k$ is a connected partition of $G$. Furthermore, by \cref{lem:components-have-bd-weak-diam}, each part of $\mathscr{P}_k$ has weak-diameter (hence weak-radius) at most $2e_h\leq R_h$, and, by \cref{clm:parts-of-P^-}, each part of $\mathscr{P}^-$ has weak-radius at most $2r_h+\delta_h+2e_h=R_h$. This, along with the following claim, proves that $\mathscr{P}$ is a $(d_h,R_h)$-coarsifier of $G$.

\begin{claim}
If $X,Y\in \mathscr{P}$ have distance at most $d_h$, then $X$ and $Y$ are either equal or adjacent.
\end{claim}

\begin{subproof}
Let $P$ be an $(X,Y)$-path in $G$ with length at most $d_h$. It suffices to show that there exists $X',Y'\in \mathscr{P}$ such that $V(P)\subseteq X'\cup Y'$. Then, since $P$ is connected, $X'$ and $Y'$ are equal or adjacent. Furthermore, since $\mathscr{P}$ is a partition of $V(G)$ and $P$ also intersects $X$ and $Y$, we have $\set{X,Y}\subseteq \set{X',Y'}$, which implies the outcome of the claim.

\textbf{Case (1)} $V(P)\cap B_G(\pi,\delta_h-1)\not=\emptyset$: Since $P$ has length at most $d_h<\Delta_h$, $V(P)\subseteq B_G(\pi,\delta_h-1)\cup L_0$ and $P$ may only enter a component $C$ of $G[L_0]$ through $\bot(C)$. If $V(P)\subseteq B^-$, then $P$ lies in a component of $G[B^-]$, and so $P$ lies in some part of $\mathscr{P}^-$, which implies the outcome of the claim. Hence, we may assume that $V(P)\cap \full(0)\not=\emptyset$. That is, $P$ intersects at least one full component of $G[L_0]$. 
Therefore, \cref{lem:full-components-are-far-at-the-bottom} implies that $P$ intersects exactly one full component of $G[L_0]$, call it $F$.
Let $\pi_\alpha$ be a class of $\pi$ such that $V(P)\cap B_G(\pi_\alpha,\delta_h-1)\not=\emptyset$. By \cref{clm:parts-of-P^-}, there is a part $Z$ of $\mathscr{P}^-$ that consists of $B_G(\pi_\alpha,\delta_h-1)$ and the tiny components of $G[L_0]$ that are adjacent to it. Observe that if $V(P)\cap B_G(\pi_\beta,\delta_h-1)\not=\emptyset$ for some class $\pi_\beta$, then $\dist_G(\pi_\alpha,\pi_\beta)< 2\delta_h+d_h\leq 2\delta_h+2e_h\leq 2(s_h-2r_h)$, so $\pi_\alpha=\pi_\beta$. It follows that $V(P)\subseteq Z\cup V(F)$. Hence, by letting $W$ be the part of $\mathscr{P}_0$ that contains $F$, we have that $V(P)\subseteq Z\cup W$, as required.

\textbf{Case (2)} $V(P)\cap B_G(\pi,\delta_h-1)=\emptyset$: Note that, if $V(P)$ intersects a tiny component $C$ of $G[L_0]$, then, since $C$ is only adjacent to $B_G(\pi,\delta_h-1)$ in $G$, either $P\subseteq C$ or $V(P)\cap B_G(\pi,\delta_h-1)\not=\emptyset$. Thus $P\subseteq C$, which, by \cref{clm:parts-of-P^-} implies that $P$ lies in some part of $\mathscr{P}^-$. Now suppose that $P$ is disjoint from all tiny components of $G[L_0]$. Consequently, $V(P)\cap B^-=\emptyset$, and so $V(P)\subseteq \bigcup\bigcup_{k\geq0}\mathscr{P}_k$. Then \cref{lem:path-between-layers} implies that there exists $X',Y'\in \bigcup_{k\geq0}\mathscr{P}_k$ such that $V(P)\subseteq X'\cup Y'$.
\end{subproof}

This completes the proof of the lemma.
\end{proof}

The following lemma is where we apply induction.

\begin{lemma}\label{lem:G[B]-when-n<h}
If $2\leq n<h$, then $G$ has a $(d_n, R_n)$-coarsifier.
\end{lemma}

\begin{proof}
We first obtain a connected partition $\mathscr{P}_B$ of $G[B]$ such that each part has weak-radius at most $R_n$ in $G$, and each anti-complete pair in $\mathscr{P}_B$ has distance more than $d_n$ in $G[B]$. Thus, $\mathscr{P}_B$ is nearly a $(d_n, R_n)$-coarsifier of $G[B]$ except that the weak-radius of each part is measured in $G$ instead of $G[B]$. We then show that $\mathscr{P}_B$ extends to a $(d_n,R_n)$-coarsifier of $G$.

Let $\mathdefine{H}$ be the possibly infinite graph obtained from $G[B]$ by contracting each $F\in \mathscr{P}_0$ to a new vertex $\mathdefine{v_F}$ and subdividing its incident edges $e_n$ times, as in \Cref{fig:H}. We call the resulting path of length $e_n+1$ a \define{leg} at $v_F$. Note that $G[B^-]$ is a subgraph of $H$.

\begin{figure}[h]
    \centering
    \begin{tikzpicture}[y=0.5cm]

        \foreach \s in {0,7.6} {
            \begin{scope}[xshift=\s cm]
                \draw[ball, rounded corners=0.4cm] (0,-0.9) rectangle (6.3,3.34);
                \node at (3.15,-1.6) {$B_G(\pi,\delta_n-1)$};
                \draw[region, rounded corners=0.17cm] (1.95,3.66) rectangle (2.65,5.34);
                \begin{scope}[faint]
                    \draw plot coordinates {(0.6,3) (0.8,2) (1,1) (1.3,0)};
                    \draw plot coordinates {(1.3,3) (1.5,2) (1,1)};
                    \draw plot coordinates {(1.5,2) (2,1) (2.4,2) (2.3,3)};
                    \draw plot coordinates {(1.8,0) (2,1)};
                    \draw plot coordinates {(2.4,2) (3,1) (3.4,2) (3.2,3)};
                    \draw plot coordinates {(3.2,0) (3,1)};
                    \draw plot coordinates {(3.4,2) (3.8,3)};
                    \draw plot coordinates {(3.4,2) (4.1,1) (4.6,2) (4.8,3)};
                    \draw plot coordinates {(3.9,0) (4.1,1)};
                    \draw plot coordinates {(4.8,0) (5.1,1) (5.5,2) (5.8,3)};
                    \draw plot coordinates {(4.6,2) (5.1,1)};
                    \draw plot coordinates {(2.15,5) (2.3,4) (2.45,5)};
                \end{scope}
                \draw[region, rounded corners=0.18cm] (0.8,-0.5) rectangle (5.4,0.4);
                \node at (3.1,-0.05) {$\pi$};
                \draw (2.3,3) -- (2.3,4);
                \foreach \x in {0.6, 1.3, 2.3, 3.2, 3.8, 4.8, 5.8} \node[vertex] at (\x,3) {};
                \node[vertex=theme] at (2.3,4) {};
            \end{scope}
        }

        \draw[region=DarkGoldenrod, rounded corners=0.2cm] (0.13,3.5) -- (1.82,3.5) -- (1.82,6.5) -- (2.78,6.5) -- (2.78,3.5) -- (4.27,3.5)
            -- (4.27,6.5) -- (3.72,6.5) -- (3.72,8.5) -- (0.88,8.5) -- (0.88,6.5) -- (0.13,6.5) -- cycle;
        \draw[region=DarkGoldenrod, rounded corners=0.2cm] (4.4,3.5) -- (6.2,3.5) -- (6.2,6.5) -- (5.78,6.5) -- (5.78,8.5) -- (4.82,8.5) -- (4.82,6.5) -- (4.4,6.5) -- cycle;
        \foreach \a/\b/\c/\d/\col in {0.3/1.65/4/6/figblue, 2.95/4.1/4/6/figblue, 4.57/6.03/4/6/figblue, 1.05/3.55/7/8/figgrey, 4.99/5.61/7/8/figgrey}
            \draw[region=\col, rounded corners=0.17cm] (\a,\c-0.34) rectangle (\b,\d+0.34);
        \foreach \y in {4,7} \draw[layer line] (0,\y) -- (6.3,\y);
        \begin{scope}[faint]
            \draw plot coordinates {(1.25,4) (0.95,5) (0.6,4) (0.5,5) (0.7,6) (0.95,5)};
            \draw plot coordinates {(1.25,4) (1.45,5) (1.35,6)};
            \draw plot coordinates {(3.25,6) (3.15,5) (3.25,4) (3.5,5) (3.8,4) (3.9,5) (3.8,6)};
            \draw plot coordinates {(4.8,5) (4.9,4) (5.3,5) (5.7,4) (5.85,5) (5.75,6)};
            \draw plot coordinates {(5.3,5) (5.25,6)};
            \draw plot coordinates {(1.35,7) (1.9,8) (2.65,8) (3.2,7)};
            \draw plot coordinates {(5.15,8) (5.3,7) (5.45,8)};
        \end{scope}
        \foreach \a/\b/\y in {0.6/0.6/4, 1.25/1.3/4, 3.25/3.2/4, 3.8/3.8/4, 4.9/4.8/4, 5.7/5.8/4, 1.35/1.35/7, 3.2/3.25/7, 5.3/5.25/7} {
            \draw (\a,\y) -- (\b,\y-1);
            \node[vertex] at (\b,\y-1) {};
            \node[vertex=theme] at (\a,\y) {};
        }

        \begin{scope}[xshift=7.6cm]
            \foreach \x/\y in {0.6/2.3, 1.3/2.3, 3.2/2.3, 3.8/2.3, 4.8/5.3, 5.8/5.3} {
                \draw[DarkGoldenrod] (\x,3) -- (\y,8.5);
                \foreach \t in {0.2,0.4,0.6,0.8} \node[vertex=DarkGoldenrod, minimum size=3pt] at ($(\x,3)!\t!(\y,8.5)$) {};
                \node[vertex] at (\x,3) {};
            }
            \node[vertex=DarkGoldenrod, minimum size=6pt, label=above:$v_F$] at (2.3,8.5) {};
            \node[vertex=DarkGoldenrod, minimum size=6pt, label=above:$v_{F'}$] at (5.3,8.5) {};
            \draw[measure brace, decoration={raise=5pt}] (0.6,3.2) -- node[above left=5pt] {$e_n+1$} (2.2,8.4);
            \node at (0.3,10) {$H$};
        \end{scope}

        \node at (0.45,10) {$G[B]$};
        \node at (2.3,9.05) {$F$};
        \node at (5.33,9.15) {$F'$};
        \draw[->, line width=1pt] (6.6,5) -- (7.4,5);
        \draw[measure brace] (-0.15,3.9) -- node[left=5pt] {$L_0$} (-0.15,6.1);
        \draw[measure brace] (-0.15,6.9) -- node[left=5pt] {$L_1$} (-0.15,9.1);
    \end{tikzpicture}
    \caption{Construction of $H$ from $G[B]$ in the proof of \cref{lem:G[B]-when-n<h}.}
    \label{fig:H}
\end{figure}
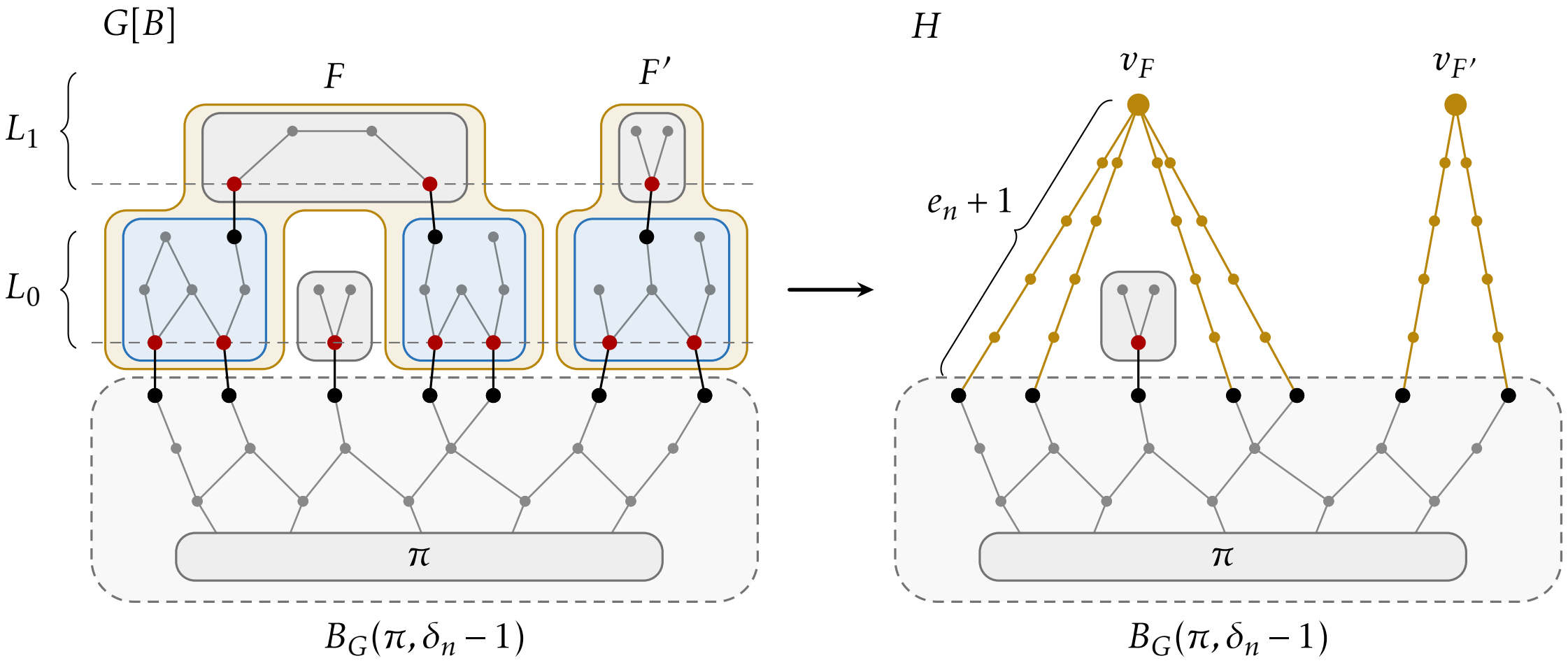

\begin{claim}\label{clm:distortion}
$\dist_G(x,y)\leq \dist_H(x,y)$ for all $x,y\in B^-$.
\end{claim}

\begin{subproof}
Let $P$ be a shortest $(x,y)$-path in $H$. Suppose $Q=q_1q_2\cdots q_t$ is a maximal subpath of $P$ whose inner vertices lie in $H-B^-$. Then there exists $F\in \mathscr{P}_0$ such that $Q$ is the union of two legs at $v_F$. Thus $Q$ has length $2e_n+2$. Since $F$ has weak-diameter at most $2e_n$ by \cref{lem:components-have-bd-weak-diam}, there exists a $(q_1,q_t)$-path $Q'$ in $G$ with length at most $2e_n+2$. Therefore, by replacing each such subpath $Q$ of $P$ by its corresponding $Q'$, we obtain an $(x,y)$-walk in $G$ with length at most $\len(P)=\dist_H(x,y)$.
\end{subproof}

Define $\mathdefine{U_H}\coloneqq U\cup V(H-B^-)$.

\begin{claim}\label{clm:H-is-clean}
$H$ is $(h,s_{n+1},U_H)$-clean.
\end{claim}

\begin{subproof}
Assume for a contradiction that there exists a $U_H$-avoiding subdivision of $T_h$ in $H$ with weak-radius at most $s_{n+1}$, say $S$. We show that there exists a $U$-avoiding subdivision of $T_h$ in $G$ with weak-radius at most $s_n$, which contradicts $G$ being $(h,s_n,U)$-clean.

\begin{figure}[h]
    \centering
    \begin{tikzpicture}
        \foreach \s in {0,7.5} {
            \begin{scope}[xshift=\s cm]
                \draw[region, rounded corners=0.3cm] (0,0) rectangle (6,2.4);
                \node at (5.6,0.35) {$B^-$};
                \draw[highlight=black] (0.9,2.1) -- (0.85,1.65) -- (0.9,1.2) -- (0.55,0.4) (0.9,1.2) -- (1.15,0.8) -- (1.2,0.4)
                    (2.2,2.1) -- (2.25,1.3) -- (2.05,0.85) -- (1.85,0.4) (2.25,1.3) -- (2.55,0.4)
                    (3.7,2.1) -- (3.75,1.7) -- (4,1.35) -- (3.55,0.9) -- (3.2,0.4) (3.55,0.9) -- (3.8,0.4) (4,1.35) -- (4.65,0.95) -- (4.45,0.4) (4.65,0.95) -- (5.05,0.4);
                \foreach \x/\y in {0.9/2.1, 0.85/1.65, 0.9/1.2, 0.55/0.4, 1.15/0.8, 1.2/0.4, 2.2/2.1, 2.25/1.3, 2.05/0.85, 1.85/0.4, 2.55/0.4,
                    3.7/2.1, 3.75/1.7, 4/1.35, 3.55/0.9, 3.2/0.4, 3.8/0.4, 4.65/0.95, 4.45/0.4, 5.05/0.4}
                    \node[vertex] at (\x,\y) {};
                \node[right] at (0.9,2.05) {$q_1$};
                \node[right] at (2.2,2.05) {$q_2$};
                \node[right] at (3.7,2.05) {$q_3$};
            \end{scope}
        }

        \begin{scope}[faint]
            \draw[DarkGoldenrod] plot coordinates {(2.2,4.4) (2.8,3.94) (3.4,3.48) (4,3.02) (4.6,2.56) (5.2,2.1)};
        \end{scope}
        \foreach \x in {0.9,2.2,3.7} {
            \draw[highlight=DarkGoldenrod] (2.2,4.4) -- (\x,2.1);
            \foreach \t in {0.2,0.4,0.6,0.8} \node[vertex=DarkGoldenrod] at ($(\x,2.1)!\t!(2.2,4.4)$) {};
            \node[vertex] at (\x,2.1) {};
        }
        \node[vertex=DarkGoldenrod, minimum size=6pt, label=above:$v_F$] at (2.2,4.4) {};

        \begin{scope}[xshift=7.5cm]
            \draw[region=DarkGoldenrod, rounded corners=0.3cm] (0.4,2.65) rectangle (5.6,4.5);
            \begin{scope}[faint]
                \draw plot coordinates {(5.2,2.1) (5.1,2.95) (4.7,3.5) (4,3.45)};
                \draw plot coordinates {(4.7,3.5) (4.6,4.1) (3.3,3.95)};
                \draw plot coordinates {(1.35,3.55) (1.2,4.15) (2.1,3.75)};
            \end{scope}
            \draw[highlight=DarkGoldenrod] (0.9,2.1) -- (0.95,2.95) -- (1.35,3.55) -- (2.1,3.75) -- (2.7,4.1) -- (3.3,3.95) -- (4,3.45) -- (3.75,2.95) -- (3.7,2.1)
                (2.1,3.75) -- (2.35,3.3) -- (2.25,2.95) -- (2.2,2.1);
            \foreach \x/\y in {0.95/2.95, 1.35/3.55, 2.1/3.75, 2.7/4.1, 3.3/3.95, 4/3.45, 3.75/2.95, 2.35/3.3, 2.25/2.95} \node[vertex=DarkGoldenrod] at (\x,\y) {};
            \foreach \x in {0.9,2.2,3.7} \node[vertex] at (\x,2.1) {};
            \node at (3,3.3) {$S_F$};
            \node at (5.9,4.2) {$F$};
            \node at (0.3,5) {$S'\subseteq G$};
        \end{scope}

        \node at (0.3,5) {$S\subseteq H$};
        \draw[->, line width=1pt] (6.35,3.3) -- (7.15,3.3);
    \end{tikzpicture}
    \caption{Expanding $S$ into $S'$ in the proof of \cref{clm:H-is-clean}.}
    \label{fig:H-is-clean}
\end{figure}
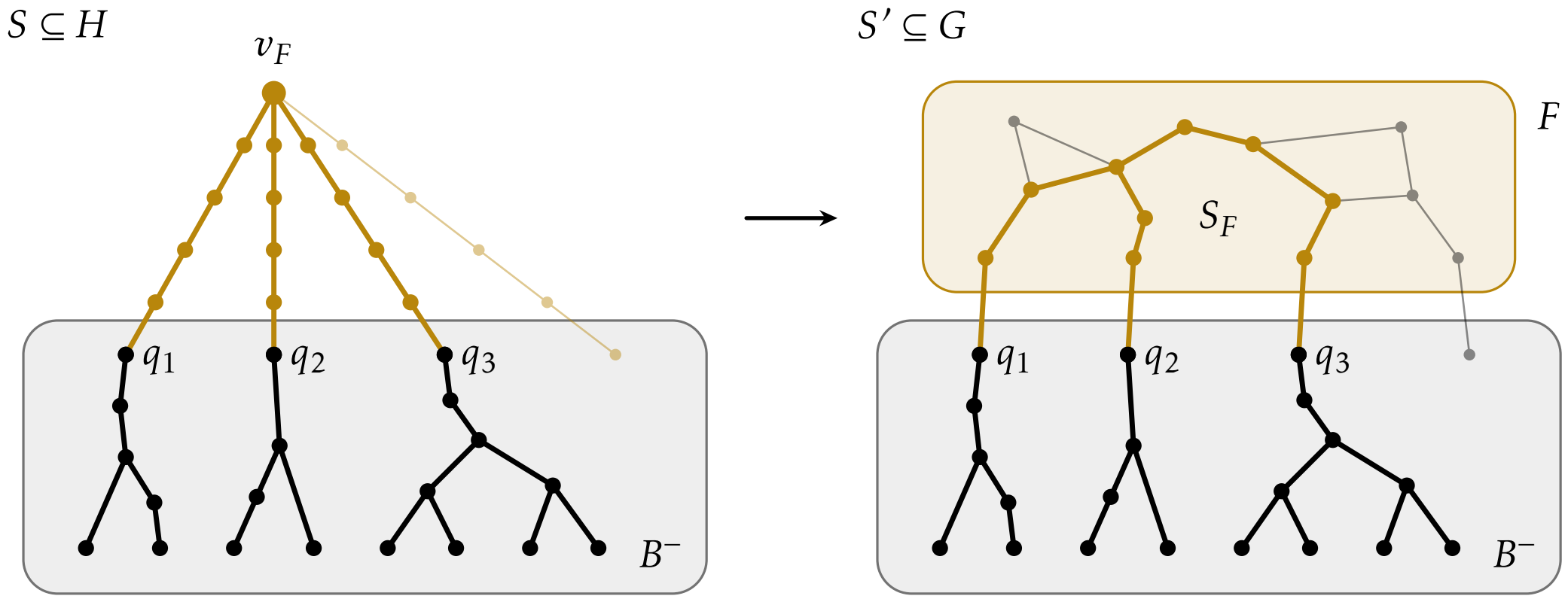

Consider each $F\in \mathscr{P}_0$. Let $\set{P_\alpha}_\alpha$ be the set of legs at $v_F$, and let $q_\alpha\in B^-$ be the endpoint of $P_\alpha$ that is different from $v_F$. Then $X\coloneqq \bigcup_\alpha(P_\alpha-q_\alpha)$ is a subdivided star with centre $v_F$. Furthermore, by definition of $H$, we have that $X$ is an induced subgraph of $H$. Now, since $X\subseteq H-B^-$, $\ell(S)\cap V(X)=\emptyset$. Therefore, since $\Delta(S)=\Delta(T_h)\leq 3$, we have $S\cap X = \bigcup_{\alpha\in A}(P_\alpha-q_\alpha)$ with $|A|\in \set{0,2,3}$. Write $Q\coloneqq \set{q_\alpha :\alpha\in A}$. Let $S_F$ be a tree in $G[F\cup Q]-\binom{Q}{2}$ with $\ell(S_F)=Q$. Note that $S_F\subseteq G$. Moreover, $S_F$ is a subdivided $K_{1,|A|}$ when $|A|\in \set{2,3}$, otherwise $S_F$ is the null graph. It follows that
\[\textstyle S'\coloneqq (S\cap G[B^-])\cup \bigcup_{F\in \mathscr{P}_0}S_F\]
is a subdivision of $T_h$ in $G$ (see \Cref{fig:H-is-clean}). Moreover, since $\ell(S)=\ell(S')$ and $U\subseteq U_H$, $S'$ is $U$-avoiding.

Let $u \in V(H)$ such that $S\subseteq H[B_H(u,s_{n+1})]$. To obtain the desired contradiction, we show that there exists a vertex $v\in V(G)$ such that $S'\subseteq G[B_G(v,s_n)]$. Choose a vertex $v\in B^-$ as follows: If $u\in B^-$, put $v\coloneqq u$. Otherwise $u$ lies in a leg $P$ at $v_F$ for some $F\in \mathscr{P}_0$, so choose $v$ to be the endpoint of $P$ that lies in $B^-$.

Since legs have length $e_n+1$, we have $B_H(u,s_{n+1})\subseteq B_H(v,s_{n+1}+e_n+1)$. Therefore, since $v\in B^-$, \cref{clm:distortion} implies that $B_H(u,s_{n+1})\cap B^-\subseteq B_G(v,s_{n+1}+e_n+1)$. Hence, $V(S)\cap B^-\subseteq B_G(v,s_{n+1}+e_n+1)$. Note that, for each non-null $S_F$, $S_F-\ell(S_F)$ has weak-diameter at most $2e_n$ by \cref{lem:components-have-bd-weak-diam}, and $\ell(S_F)\subseteq V(S)\cap B^-$. Thus 
\[\textstyle V(S')=(V(S)\cap B^-)\cup \bigcup_{F\in \mathscr{P}_0}V(S_F)\subseteq B_G(V(S)\cap B^-, 2e_n+1) \subseteq B_G(v,s_{n+1}+3e_n+2).\]
Therefore, since  
$s_{n+1}+3e_n+2=s_n$,
$S'$ has weak-radius at most $s_n$ in $G$, the desired contradiction.
\end{subproof}

\begin{claim}\label{clm:finding-rich}
For each $v\in V(H)$ and each $\alpha \leq t_{n+1}$, if $S_H(v, \alpha)$ contains three vertices that are pairwise at distance more than $D_{n+1}$ in $H$, then $B_H(v,\alpha)$ contains an $(n+1,r_{n+1},U_H)$-rich vertex of $H$.
\end{claim}

\begin{subproof}
Let $\mathdefine{v_1, v_2, v_3}\in S_H(v, \alpha)$ be pairwise at distance more than $D_{n+1}$ in $H$.

Let $\mathdefine{T}$ be a BFS-spanning tree of $H[B_H(v, \alpha)]$ rooted at $v$ and let $\mathdefine{K}$ be the subtree of $T$ whose set of leaves is $\set{v_1,v_2,v_3}$. Then $K$ is a subdivided $K_{1,3}$. Let $\mathdefine{v_0}$ be the unique degree-$3$ vertex of $K$. Note that each branching path $v_0Kv_i$ of $K$ has length at most $2\alpha\leq 2t_{n+1}$.
For each $i\in [3]$, since $V(H)=B_H(\pi,\delta_n+\max\set{\Delta_n-2,e_n})=B_H(\pi,\delta_n+e_n)$, there exists $\mathdefine{w_i}\in \pi$ such that $\dist_H(w_i,v_i)\leq \delta_n+e_n$.

To prove the claim, we find a $(v_0, n+1, r_{n+1},U_H)$-spike in $H$. First, observe that if $B_H(w_i,\delta_n+e_n)\cap B_H(w_j,\delta_n+e_n)\not=\emptyset$ for some $i\not=j$, then $\dist_H(v_i,v_j)\leq \dist_H(v_i,w_i)+\dist_H(w_i,w_j) +\dist_H(w_j,v_j) \leq 4(\delta_n+e_n)=D_{n+1}$,
a contradiction. Hence,
\begin{equation}\label{eq:finding-rich:1}
\text{$B_H(w_1,\delta_n+e_n)$, $B_H(w_2,\delta_n+e_n)$, $B_H(w_3,\delta_n+e_n)$ are pairwise disjoint.}
\end{equation}
In particular, $w_1$, $w_2$, $w_3$ are distinct elements of $\pi$, so $\pi$ is the set of $(n,r_n,U)$-rich vertices of $G$. For each $i\in [3]$, let $W_i$ be a $(w_i,n,r_n,U)$-spike in $G$. Since $W_i\subseteq G[B_G(w_i,r_n)]$ and $r_n\leq \delta_n-1$, 
we have $W_i\subseteq G[B_G(\pi,\delta_n-1)]\subseteq G[B^-]$. Thus, $W_i$ is a $(w_i,n,r_n,U_H)$-spike in $H$. Specifically, since $r_n\leq \delta_n+e_n$,
\begin{equation}\label{eq:finding-rich:2}
\text{each $W_i$ is a $(w_i,n,r_n,U_H)$-spike in $H[B_H(w_i,\delta_n+e_n)]$.}
\end{equation}
Next, recall that $v_i\in B_H(w_i,\delta_n+e_n)$, so $B_H(w_i,\delta_n+e_n)$ intersects $v_0Kv_i$. If $B_H(w_i,\delta_n+e_n)$ intersects $v_0Kv_j$ with $i\not=j$, say at a vertex $u$, then $\dist_H(v_i,u)\leq\dist_H(v_i,w_i)+\dist_H(w_i,u)\leq 2(\delta_n+e_n)$. Observe that, in $T$, $u$ is an ancestor of $v_j$ or $u$ is an ancestor of both vertices in $\set{v_1,v_2,v_3}\setminus \set{v_j}$. In either case, $u$ is an ancestor of $v_k$ where $k\not=i$. Thus, $\alpha=\dist_H(v,v_k)=\dist_H(v,u)+\dist_H(u,v_k)$. This, along with $\alpha=\dist_H(v,v_i) \leq \dist_H(v,u)+\dist_H(u,v_i)$, implies that
\begin{align*}
\dist_H(v_i,v_k)\leq \dist_H(v_i,u)+\dist_H(u,v_k) &=\dist_H(v_i,u)+(\alpha-\dist_H(v,u))\\
&\leq 2\dist_H(v_i,u) \leq 4(\delta_n+e_n) = D_{n+1},
\end{align*}
a contradiction. Hence,
\begin{equation}\label{eq:finding-rich:3}
\text{$B_H(w_i,\delta_n+e_n)$ intersects $v_0Kv_j$ if and only if $i=j$.}
\end{equation}

For each $i\in [3]$, let $P_i$ be a shortest $(v_0,V(W_i))$-path in $v_0Kv_i\cup H[B_H(w_i,\delta_n+e_n)]$. Then \cref{eq:finding-rich:1,eq:finding-rich:2,eq:finding-rich:3} imply that $\bigcup_{i\in [3]}P_i\cup W_i$ contains a $(v_0,n+1,2t_{n+1}+(\delta_n+e_n)+2r_n, U_H)$-spike, as in \Cref{fig:finding-rich}. Therefore, since $\bigcup_{i\in [3]}P_i\cup W_i \subseteq H$ and $r_{n+1}=2t_{n+1}+(\delta_n+e_n)+2r_n$,
it follows that $H$ contains a $(v_0,n+1,r_{n+1}, U_H)$-spike, as required.
\end{subproof}

\begin{figure}[h]
    \centering
    \begin{tikzpicture}
        \foreach \x/\i in {1.75/1, 6.5/2, 11.25/3} {
            \draw[ball] (\x,0) circle (1.7);
            \node at (\x,-2.05) {$B_H(w_{\i},\delta_n+e_n)$};
        }

        \begin{scope}[faint]
            \draw plot coordinates {(2.6,1.15) (2.1,1.25) (1.65,1.1)};
            \draw plot coordinates {(6.5,1.05) (6.85,1.2) (7.2,1.05)};
            \draw plot coordinates {(10.4,1.05) (10.9,1.2) (11.35,1.1)};
            \draw[figblue] plot coordinates {(1.6,-0.3) (2.25,-0.25) (2.6,0.05) (3.1,0.2)};
            \draw[figblue] plot coordinates {(2.25,-0.25) (2.85,-0.65)};
            \draw[figblue] plot coordinates {(5.75,0.55) (6.45,0.25) (6.85,0.45) (7.3,0.35)};
            \draw[figblue] plot coordinates {(10.85,0.1) (10.45,-0.1) (10.05,-0.4)};
        \end{scope}

        \draw[highlight=figblue] (1.6,-0.3) -- (1,-0.1) -- (0.4,0.3) (1,-0.1) -- (0.65,-0.4) -- (0.25,-0.5)
            (1.6,-0.3) -- (1.7,-0.85) -- (1.15,-1.35) (1.7,-0.85) -- (2.3,-1.3);
        \draw[highlight=figblue] (6.45,0.25) -- (6.5,-0.35) -- (5.85,-0.55) -- (5.1,-0.3) (5.85,-0.55) -- (5.7,-0.95) -- (5.55,-1.35)
            (6.5,-0.35) -- (7.1,-0.6) -- (7.5,-0.5) -- (7.95,-0.6) (7.1,-0.6) -- (7.2,-1.4);
        \draw[highlight=figblue] (10.55,0.6) -- (10.85,0.1) -- (11.4,-0.3) -- (12,-0.05) -- (12.6,0.35) (12,-0.05) -- (12.4,-0.4) -- (12.75,-0.55)
            (11.4,-0.3) -- (11.3,-0.9) -- (10.75,-1.3) (11.3,-0.9) -- (11.9,-1.35);
        \foreach \x/\y in {1/-0.1, 0.4/0.3, 0.65/-0.4, 0.25/-0.5, 1.7/-0.85, 1.15/-1.35, 2.3/-1.3,
            6.5/-0.35, 5.85/-0.55, 5.1/-0.3, 5.7/-0.95, 5.55/-1.35, 7.1/-0.6, 7.5/-0.5, 7.95/-0.6, 7.2/-1.4,
            10.85/0.1, 11.4/-0.3, 12/-0.05, 12.6/0.35, 12.4/-0.4, 12.75/-0.55, 11.3/-0.9, 10.75/-1.3, 11.9/-1.35}
            \node[vertex=figblue] at (\x,\y) {};

        \draw[highlight=black] (6.5,3.4) -- (5.8,3.15) -- (5.1,3.25) -- (4.4,2.85) -- (3.75,2.55) -- (3.2,2) -- (2.85,1.55) -- (2.6,1.15) -- (2.35,0.75) -- (1.95,0.5) -- (1.85,0.05) -- (1.6,-0.3);
        \draw[highlight=black] (6.5,3.4) -- (6.6,2.75) -- (6.45,2.15) -- (6.55,1.55) -- (6.5,1.05) -- (6.35,0.65) -- (6.45,0.25);
        \draw[highlight=black] (6.5,3.4) -- (7.25,3.2) -- (8,3.3) -- (8.7,2.9) -- (9.35,2.5) -- (9.85,1.95) -- (10.1,1.45) -- (10.4,1.05) -- (10.55,0.6);
        \foreach \x/\y in {6.5/3.4, 5.8/3.15, 5.1/3.25, 4.4/2.85, 3.75/2.55, 3.2/2, 2.85/1.55, 2.6/1.15, 2.35/0.75, 1.95/0.5, 1.85/0.05, 1.6/-0.3,
            6.6/2.75, 6.45/2.15, 6.55/1.55, 6.5/1.05, 6.35/0.65, 6.45/0.25,
            7.25/3.2, 8/3.3, 8.7/2.9, 9.35/2.5, 9.85/1.95, 10.1/1.45, 10.4/1.05, 10.55/0.6}
            \node[vertex] at (\x,\y) {};

        \node at (6.5,3.72) {$v_0$};
        \node at (4.55,3.3) {$P_1$};
        \node at (6.95,2.4) {$P_2$};
        \node at (8.6,3.35) {$P_3$};
        \node[left] at (1.65,1.12) {$v_1$};
        \node[right] at (7.2,1.05) {$v_2$};
        \node[right] at (11.35,1.12) {$v_3$};
        \node at (1.4,0.03) {$w_1$};
        \node at (6.85,-0.15) {$w_2$};
        \node at (11.5,0.03) {$w_3$};
        \node at (0.7,-0.95) {$W_1$};
        \node at (6.45,-1) {$W_2$};
        \node at (12.18,-0.92) {$W_3$};
    \end{tikzpicture}
    \caption{The $(v_0,n+1,2t_{n+1}+(\delta_n+e_n)+2r_n,U_H)$-spike in the proof of \cref{clm:finding-rich}.}
    \label{fig:finding-rich}
\end{figure}
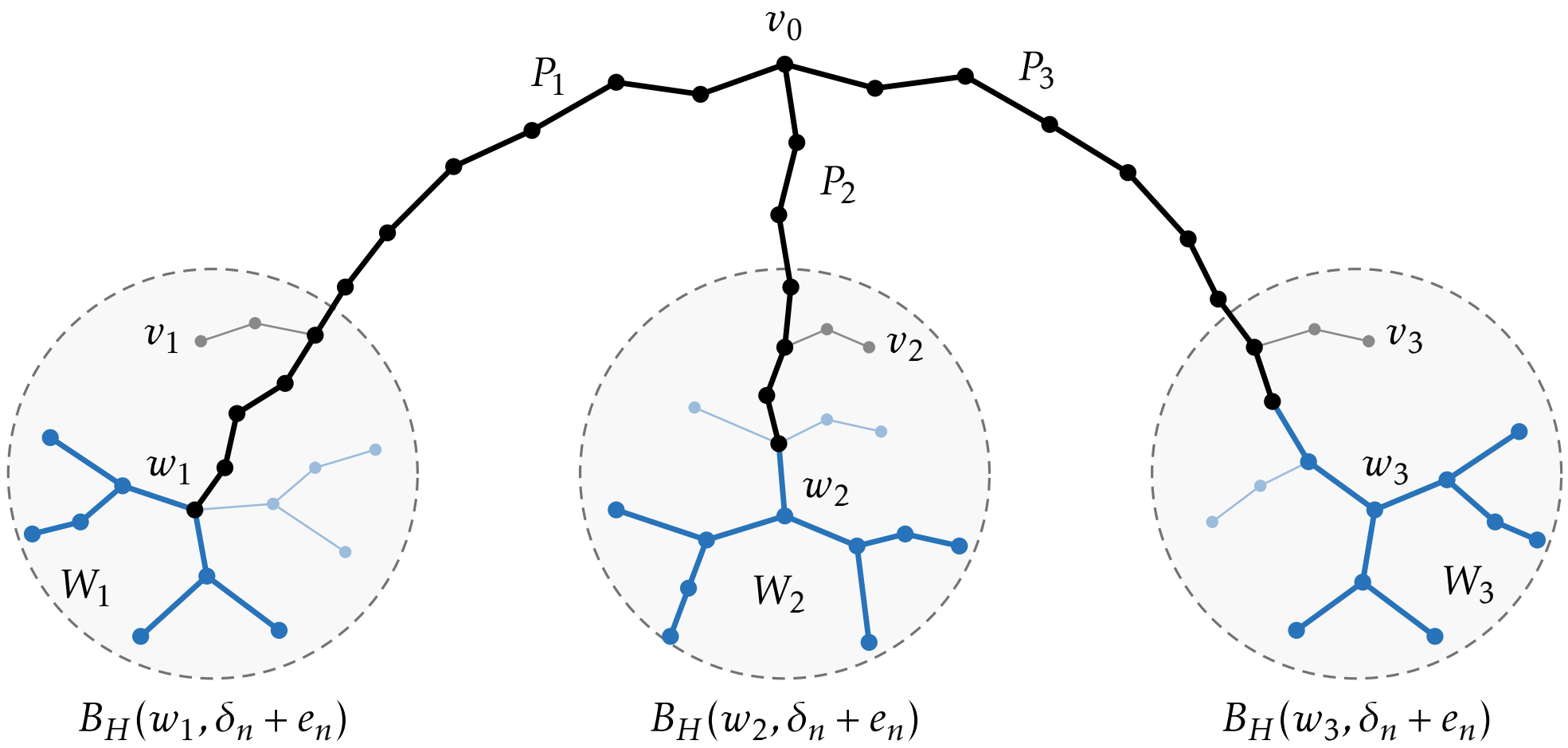

By \cref{clm:H-is-clean,clm:finding-rich}, we may apply induction to obtain a $(d_{n+1}, R_{n+1})$-coarsifier $\mathdefine{\mathscr{P}_H}$ of $H$. 

For each set of vertices $X\subseteq V(H)$, define its \define{lift} to be
\[\textstyle \mathdefine{\lift(X)}\coloneqq (X\cap B^-)\cup \bigcup\set{F\in \mathscr{P}_0:v_F\in X}.\]
It is easily seen that the following identity holds for all $X,Y\subseteq V(H)$:
\[\lift(X\cup Y)=\lift(X)\cup \lift(Y).\]

Let $\mathdefine{\mathscr{P}_B}\coloneqq \set{\lift(X):X\in \mathscr{P}_H}\setminus \set{\emptyset}$. Since $\mathscr{P}_H$ partitions the vertices of $H$, the definition of lift implies that $\mathscr{P}_B$ is a partition of $B$ such that each part of $\mathscr{P}_0$ is a subset of some part of $\mathscr{P}_B$. 

\cref{clm:lifts-are-connected,clm:non-adjacent-lifts,clm:radius-of-lifts} below show that $\mathscr{P}_B$ is a connected partition of $G[B]$ such that each part has weak-radius at most $R_n$ in $G$, and each anti-complete pair in $\mathscr{P}_B$ has distance more than $d_n$ in $G[B]$.

\begin{claim}\label{clm:lifts-are-connected}
For each connected set of vertices $X$ in $H$, $\lift(X)$ is connected in $G[B]$.
\end{claim}

\begin{subproof}
We may assume that $\lift(X)\not=\emptyset$. We start by processing $X$. For each $F\in \mathscr{P}_0$ with $v_F\not\in X$, delete from $X$ all inner vertices of legs at $v_F$. Then $X$ remains connected and $\lift(X)$ is unchanged. Now, recall that $H$ is obtained from $G[B]$ by contracting each $F\in \mathscr{P}_0$ to a vertex $v_F$, followed by subdividing the edges incident to $v_F$. With this in mind, let $H'$ be obtained from $H$ by contracting, for each $F\in \mathscr{P}_0$, the inner vertices of the legs at $v_F$ into $v_F$. Let $X'$ be the image of $X$ under this contraction. Since connectedness is preserved under contraction, $X'$ is connected in $H'$. Now, since $X'-\set{v_F\in X'}=X'\cap B^-$ and $N_{G[B]}(F)=N_{H'}(v_F)$ for all $F\in \mathscr{P}_0$, $(X'\cap B^-)\cup \bigcup\set{F\in \mathscr{P}_0:v_F\in X'}$ is connected in $G[B]$. Hence, since $X'\cap B^-=X\cap B^-$ and $\set{v_F\in X'}=\set{v_F\in X}$, $\lift(X)$ is connected in $G[B]$.
\end{subproof}

\begin{claim}\label{clm:non-adjacent-lifts}
For each pair of distinct parts $X,Y\in \mathscr{P}_H$, if $\lift(X)$ and $\lift(Y)$ are non-empty and anti-complete in $G[B]$, then $\dist_{G[B]}(\lift(X),\lift(Y))>d_n$.
\end{claim}

\begin{subproof}
First, we show that $\dist_H(X,Y)>d_{n+1}$. Assume for a contradiction that $\dist_H(X,Y)\leq d_{n+1}$. Then $X$ and $Y$ are non-empty and, since $\mathscr{P}_H$ is a $(d_{n+1}, R_{n+1})$-coarsifier of $H$, $X\cup Y$ is connected in $H$. Thus $\lift(X\cup Y)$ is connected in $G[B]$ by \cref{clm:lifts-are-connected}. Therefore, $\lift(X)\cup \lift(Y)$ is connected in $G[B]$. Since $X$ and $Y$ are different parts of $\mathscr{P}_H$, $X\cap Y=\emptyset$, and so $\lift(X)\cap \lift(Y)=\emptyset$. Hence, $\lift(X)$ and $\lift(Y)$ are adjacent in $G[B]$, a contradiction. It follows that $\dist_H(X,Y)>d_{n+1}$.

Let $P$ be a shortest $(\lift(X), \lift(Y))$-path in $G[B]$, and assume for a contradiction that $\len(P)\leq d_n$. If $P\subseteq G[B^-]$, then $P$ is a path in $H$ between $X\cap B^-$ and $Y\cap B^-$, so $\dist_H(X,Y)\leq \len(P)\leq d_n \leq d_{n+1}$, a contradiction. It follows that $P$ intersects at least one part of $\mathscr{P}_0$. Suppose $P$ intersects two distinct parts $Z,W\in \mathscr{P}_0$. Since $P\subseteq G[B]$, $P$ may only enter $Z$ through the bottom of a full component $F_Z$ of $G[L_0]$ with $V(F_Z)\subseteq Z$. Similarly, $P$ may only enter $W$ through the bottom of a full component $F_W$ of $G[L_0]$ with $V(F_W)\subseteq W$. Therefore, $\dist_G(\bot(F_Z),\bot(F_W))\leq \len(P)\leq d_n$, which, by \cref{lem:full-components-are-far-at-the-bottom}, implies that $F_Z=F_W$. This contradicts $Z$ and $W$ being different parts of $\mathscr{P}_0$. Consequently, $P$ intersects precisely one $F\in \mathscr{P}_0$.

If both $X$ and $Y$ contain $v_F$, then $\dist_H(X,Y)=0<d_{n+1}$, a contradiction. Thus, we may assume without loss of generality that $v_F\not\in X$. Hence $\lift(X)$ is disjoint from $F$. Therefore, since $P\subseteq G[B]$ and $P$ is disjoint from each part of $\mathscr{P}_0\setminus \set{F}$, the first vertex of $P$ lies in $X\cap B^-$.

\textbf{Case (1)} $v_F\not\in Y$:  Then the last vertex of $P$ lies in $Y\cap B^-$. Let $u$ be the first vertex of $P$ whose successor lies in $F$, and let $v$ be the last vertex of $P$ whose predecessor lies in $F$. Then, there exist legs $Q_u$ and $Q_v$ at $v_F$ such that $Q_u$ is a $(u,v_F)$-path and $Q_v$ is a $(v_F,v)$-path. It follows that $Pu\cup Q_u\cup Q_v \cup vP$ is an $(X,Y)$-path in $H$ with length at most 
$\len(P)+2(e_n+1)\leq d_n+2(e_n+1)= d_{n+1}$, a contradiction.

\textbf{Case (2)} $v_F\in Y$: Let $u$ be the first vertex of $P$ whose successor lies in $F$. Then, there exists a leg $Q_u$ at $v_F$ such that $Q_u$ is a $(u,v_F)$-path. It follows that $Pu\cup Q_u$ is an $(X,Y)$-path in $H$ with length at most $\len(P)+e_n+1\leq d_n+e_n+1\leq d_{n+1}$, a contradiction.
\end{subproof}

\begin{claim}\label{clm:radius-of-lifts}
For each $X\in \mathscr{P}_H$, $\lift(X)$ has weak-radius at most $R_n$ in $G$.
\end{claim}

\begin{subproof}
Since $\mathscr{P}_H$ is a $(d_{n+1},R_{n+1})$-coarsifier of $H$, there exists $x\in V(H)$ such that $X\subseteq B_H(x,R_{n+1})$. Choose a vertex $v\in B^-$ as follows: If $x\in B^-$, put $v\coloneqq x$. Otherwise $x$ lies in some leg $Q$ at $v_F$ for some $F\in \mathscr{P}_0$, so choose $v$ to be the endpoint of $Q$ that lies in $B^-$.

Since legs have length $e_n+1$, we have $B_H(x,R_{n+1})\subseteq B_H(v,R_{n+1}+e_n+1)$. In particular, $X\subseteq B_H(v,R_{n+1}+e_n+1)$. Note that, since $v\in B^-$, any path in $H$ from $v$ to some $v_F$ must intersect $N_G(F)\cap B^-$. Therefore, for each $v_F\in X$, there exists some vertex $u_F\in N_G(F)\cap B^-$ such that $u_F\in B_H(v,R_{n+1}+e_n+1)$. Then, 
\[(X\cap B^-)\cup \set{u_F:v_F\in X} \subseteq B_H(v,R_{n+1}+e_n+1)\cap B^-,\]
so \cref{clm:distortion} implies that $(X\cap B^-)\cup \set{u_F:v_F\in X} \subseteq B_G(v,R_{n+1}+e_n+1)$. Finally, since each $F\in \mathscr{P}_0$ has weak-diameter at most $2e_n$ by \cref{lem:components-have-bd-weak-diam}, $F\subseteq B_G(u_F,2e_n+1)$, hence
\[\textstyle \lift(X)\subseteq (X\cap B^-)\cup B_G(\set{u_F:v_F\in X},2e_n+1) \subseteq B_G(v,R_{n+1}+3e_n+2).\]
Therefore, since $R_{n+1}+3e_n+2=R_n$,
$\lift(X)$ has weak-radius at most $R_n$ in $G$.
\end{subproof}

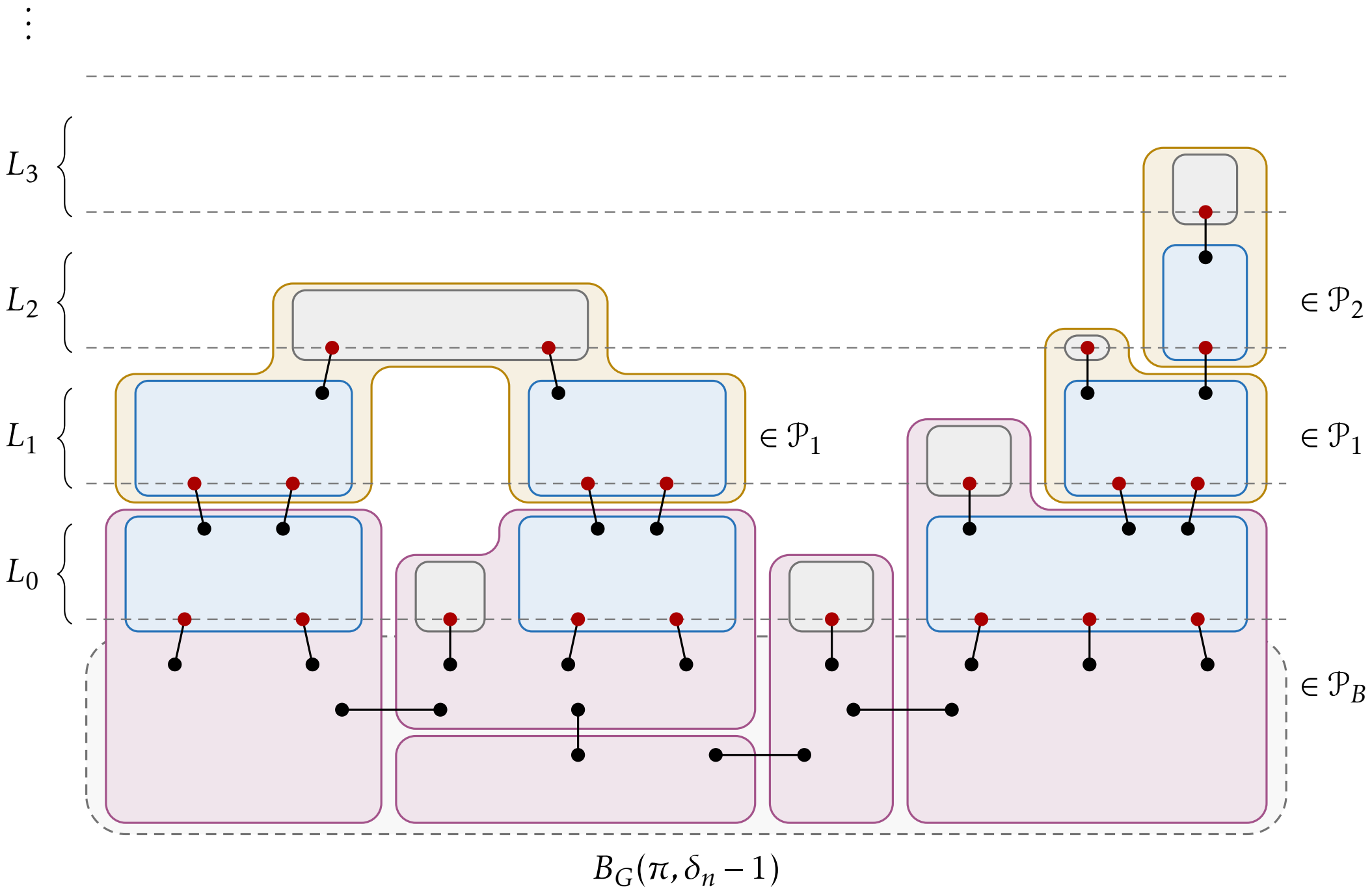
\begin{figure}[h]
    \centering
    \begin{tikzpicture}[y=0.46cm]
        \draw[ball, rounded corners=0.4cm] (-0.1,-0.75) rectangle (12.1,3.62);
        \node at (6,-1.55) {$B_G(\pi,\delta_n-1)$};

        \begin{scope}[rounded corners=0.2cm]
            \draw[region=DarkOrchid] (0.1,-0.5) rectangle (2.9,6.42);
            \draw[region=DarkOrchid] (3.05,-0.5) rectangle (6.7,1.42);
            \draw[region=DarkOrchid] (3.05,1.58) -- (6.7,1.58) -- (6.7,6.42) -- (4.1,6.42) -- (4.1,5.42) -- (3.05,5.42) -- cycle;
            \draw[region=DarkOrchid] (6.85,-0.5) rectangle (8.1,5.42);
            \draw[region=DarkOrchid] (8.25,-0.5) -- (11.9,-0.5) -- (11.9,6.42) -- (9.5,6.42) -- (9.5,8.42) -- (8.25,8.42) -- cycle;
            \draw[region=DarkGoldenrod] (0.2,6.58) -- (2.8,6.58) -- (2.8,9.58) -- (4.2,9.58) -- (4.2,6.58) -- (6.6,6.58) -- (6.6,9.42)
                -- (5.2,9.42) -- (5.2,11.42) -- (1.8,11.42) -- (1.8,9.42) -- (0.2,9.42) -- cycle;
            \draw[region=DarkGoldenrod] (9.65,6.58) -- (11.9,6.58) -- (11.9,9.42) -- (10.5,9.42) -- (10.5,10.42) -- (9.65,10.42) -- cycle;
            \draw[region=DarkGoldenrod] (10.65,9.58) rectangle (11.9,14.42);
        \end{scope}

        \foreach \a/\b/\c/\d/\col in {
            0.3/2.7/4/6/figblue, 3.25/3.95/4/5/figgrey, 4.3/6.5/4/6/figblue, 7.05/7.9/4/5/figgrey, 8.45/11.7/4/6/figblue,
            0.4/2.6/7/9/figblue, 4.4/6.4/7/9/figblue, 8.45/9.3/7/8/figgrey, 9.85/11.7/7/9/figblue,
            2/5/10/11/figgrey, 9.85/10.3/10/10/figgrey, 10.85/11.7/10/12/figblue,
            10.95/11.6/13/14/figgrey}
            \draw[region=\col, rounded corners=0.13cm] (\a,\c-0.27) rectangle (\b,\d+0.27);
        \foreach \y in {4,7,10,13,16} \draw[layer line] (-0.1,\y) -- (12.1,\y);

        \foreach \a/\b/\y in {
            0.9/0.8/4, 2.1/2.2/4, 3.6/3.6/4, 4.9/4.8/4, 5.9/6/4, 7.48/7.48/4, 9/8.9/4, 10.1/10.1/4, 11.2/11.3/4,
            1/1.1/7, 2/1.9/7, 5/5.1/7, 5.8/5.7/7, 8.88/8.88/7, 10.4/10.5/7, 11.2/11.1/7,
            2.4/2.3/10, 4.6/4.7/10, 10.08/10.08/10, 11.28/11.28/10, 11.28/11.28/13} {
            \draw (\a,\y) -- (\b,\y-1);
            \node[vertex] at (\b,\y-1) {};
            \node[vertex=theme] at (\a,\y) {};
        }
        \foreach \a/\b/\c/\d in {2.5/2/3.5/2, 4.9/2/4.9/1, 6.3/1/7.2/1, 7.7/2/8.7/2} {
            \draw (\a,\b) -- (\c,\d);
            \node[vertex] at (\a,\b) {};
            \node[vertex] at (\c,\d) {};
        }

        \foreach \k in {0,1,2,3} \draw[measure brace] (-0.25,3*\k+3.9) -- node[left=5pt] {$L_{\k}$} (-0.25,3*\k+6.1);
        \node at (-0.68,17.4) {$\vdots$};
        \node[right] at (12.1,2.5) {$\in\mathscr{P}_B$};
        \node[right] at (6.6,8) {$\in\mathscr{P}_1$};
        \node[right] at (12.1,8) {$\in\mathscr{P}_1$};
        \node[right] at (12.1,11) {$\in\mathscr{P}_2$};
    \end{tikzpicture}
    \caption{The connected partition $\mathscr{P}$ of $G$ in the proof of \cref{lem:G[B]-when-n<h}.}
    \label{fig:P-induction}
\end{figure}

As illustrated in \Cref{fig:P-induction}, $\mathdefine{\mathscr{P}}\coloneqq \mathscr{P}_B\cup \bigcup_{k\geq1}\mathscr{P}_k$ is a connected partition of $G$. Furthermore, each part of $\mathscr{P}_B$ has weak-radius at most $R_n$ in $G$ by \cref{clm:radius-of-lifts}, and each part of $\mathscr{P}_k$ has weak-diameter (hence weak-radius) at most $2e_n\leq R_n$ by \cref{lem:components-have-bd-weak-diam}. This, along with the following claim, proves that $\mathscr{P}$ is a $(d_n,R_n)$-coarsifier of $G$.

\begin{claim}
If $X,Y\in \mathscr{P}$ have distance at most $d_n$ in $G$, then $X$ and $Y$ are either equal or adjacent.
\end{claim}

\begin{subproof}
Let $P$ be an $(X,Y)$-path in $G$ with length at most $d_n$.

\textbf{Case (1)} $V(P)\cap B^-\not=\emptyset$: We show that $P\subseteq G[B]$. Since tiny components of $G[L_0]$ are only adjacent to $B_G(\pi,\delta_n-1)$, either $P$ intersects $B_G(\pi,\delta_n-1)$, or $P$ is contained in some tiny component of $G[L_0]$. In the former case, since $\len(P)\leq d_n<\Delta_n$, $V(P)\subseteq B_G(\pi,\delta_n-1)\cup L_0 \subseteq B$. In the latter case, $P \subseteq G[L_0]\subseteq G[B]$. Therefore, $P$ is a path in $G[B]$. Since $\mathscr{P}_B$ partitions $B$ and the endpoints of $P$ lie in $B$, it follows that $X,Y\in \mathscr{P}_B$. Then, by \cref{clm:non-adjacent-lifts}, $X$ and $Y$ are equal or adjacent, as required.

\textbf{Case (2)} $V(P)\cap B^-=\emptyset$: So $V(P)\subseteq \bigcup\bigcup_{k\geq0}\mathscr{P}_k$. Then \cref{lem:path-between-layers} implies that there exists $X',Y'\in \bigcup_{k\geq0}\mathscr{P}_k$ such that $V(P)\subseteq X'\cup Y'$. Define $X'', Y''\in \mathscr{P}$ as follows. If $X'\in \bigcup_{k\geq 1}\mathscr{P}_k$, then $X''\coloneqq X'$, otherwise $X'\in \mathscr{P}_0$, so define $X''$ to be the unique part of $\mathscr{P}_B$ that contains $X'$. Define $Y''$ analogously. Then $V(P)\subseteq X''\cup Y''$. Now, since $P$ is connected, $X''$ and $Y''$ are equal or adjacent. Furthermore, since $\mathscr{P}$ is a partition of $V(G)$ and $P$ also intersects $X$ and $Y$, we have $\set{X,Y}\subseteq \set{X'',Y''}$, which implies the claim.
\end{subproof}

This completes the proof of the lemma.
\end{proof}

This completes the proof of the theorem.
\end{proof}

\begin{theorem}
\label{thm:clean-yields-coarsifier}
For all $h,d\in \mathbb{N}$ with $h\geq 2$, every $(h,500^{h-1} d, \emptyset)$-clean possibly infinite graph has a $(d,500^{h-1} d)$-coarsifier.
\end{theorem}

\begin{proof}
Define $d_n, D_n, r_n, \Delta_n, e_n, t_n, \delta_n, s_n, R_n \in \mathbb{N}$ for all $n \in \{2,\dots,h\}$
as in the statement of \cref{thm:coarsifer-technical}. We first show that $s_2, R_2 \leqslant 500^{h-1}d$. To do so, we bound
each quantity with subscript $n$ by a multiple of $D_n$, and then bound $D_n$.

The definitions immediately give $\Delta_n = 8D_n + 2$, $e_n = 18D_n + 7$, $t_n = 44D_n + 16$ and
$\Delta_n + t_n = 52D_n + 18$. In particular, $D_{n+1} \geqslant 4e_n = 72D_n + 28$, so $D_n \geqslant D_2 = d \geqslant 1$
for all $n$, and $D_n \geqslant 100$ for $n \geqslant 3$. We claim that, for all $n$,
\begin{equation}
\label{eq:level}
\Delta_n \leqslant 10D_n,\enspace e_n \leqslant 25D_n,\enspace t_n \leqslant 60D_n,\enspace
r_n \leqslant 99D_n,\enspace \delta_n \leqslant 100D_n.
\end{equation}
The first three bounds hold since $D_n \geqslant 1$, and the last follows from the fourth since
$\delta_n = \max\{52D_n + 18, r_n\} + 1$. The bound on $r_n$ is clear for $n = 2$. For $n \geqslant 3$, since
$r_{n-1} < \delta_{n-1}$ and $\delta_{n-1} + e_{n-1} = \tfrac14 D_n$, we have
$2r_{n-1} + \delta_{n-1} + e_{n-1} \leqslant 3(\delta_{n-1} + e_{n-1}) = \tfrac34 D_n$, so, as $D_n \geqslant 100$,
\[r_n = (2r_{n-1} + \delta_{n-1} + e_{n-1}) + 2t_n \leqslant \tfrac34 D_n + 88D_n + 32 \leqslant 99D_n.\]

By \cref{eq:level}, $D_{n+1} = 4(\delta_n + e_n) \leqslant 500D_n$, so $D_h \leqslant 500^{h-2}d$. Also by \cref{eq:level},
$s_h = \max\{4r_h, 2r_h + \delta_h + e_h\} \leqslant 400D_h$ and $R_h = 2r_h + \delta_h + 2e_h \leqslant 400D_h$.
Going from $s_h$ to $s_2$ adds little, since $3e_n + 2 \leqslant 100D_n$ and $D_n \leqslant 72^{n-h}D_h$:
\[
  \textstyle s_2 = s_h + \sum_{n=2}^{h-1} (3e_n + 2) \leqslant 400D_h + 100D_h \sum_{j \geqslant 1} 72^{-j} \leqslant 402D_h,
\]
and likewise $R_2 \leqslant 402D_h$. Therefore $s_2, R_2 \leqslant 402 \cdot 500^{h-2}d \leqslant 500^{h-1}d$, as claimed.

Now, consider any $(h,500^{h-1} d,\emptyset)$-clean possibly infinite graph $G$. Then $G$ is $(h,s_2,\emptyset)$-clean. Observe that, for each $v\in V(G)$ and each $\alpha>0$, if $S_G(v,\alpha)$ contains three vertices that are pairwise at distance more than $D_2=d$ in $G$, then $B_G(v,\alpha)$ contains a vertex $u$ with degree at least $3$ in $G$. Then, since $r_2=1$, $u$ is a $(2,r_2,\emptyset)$-rich vertex of $G$. Therefore, we may apply \cref{thm:coarsifer-technical} to $G$ with $n=2$, which yields a $(d_2,R_2)$-coarsifier $\mathscr{P}$. Since $d_2=d$ and $R_2\leq 500^{h-1} d$, $\mathscr{P}$ is a $(d,500^{h-1} d)$-coarsifier of $G$.
\end{proof}

The following lemma is well-known; see \cite[Proof of Lemma 5(c)]{claus2026erdhosposapropertyrootedtree} for a proof.

\begin{lemma}
\label{lem:bin-tree}
$T_h$ contains every tree with at most $h$ vertices as a minor.
\end{lemma}

\subsection{Using a Coarsifier}

We are now ready to prove the following theorem, which implies \cref{thm:main-intro,thm:main-infinite-packing}.

\begin{theorem}
\label{thm:main-technical}
For each tree $T$, every cardinal number $\kappa$, every $d\in \mathbb{N}$ and every possibly infinite graph $G$, either $G$ has a $d$-packing of $\kappa$ minor-models of $T$, or there exist $\mu<\kappa$ and $X\subseteq V(G)$ with $|X|\leq2|V(T)|\cdot \mu$ such that $G-B_G(X,500^{|V(T)|}d)$ is $T$ minor-free.
\end{theorem}

\begin{proof}
We may assume that $G$ does not have a $d$-packing of $\kappa$ minor-models of $T$. Furthermore, if $|V(T)|=1$, then the theorem holds with $X$ a maximal $d$-packing of single vertices. Hence, we may also assume that $|V(T)|\geq 2$.

Let $\mathdefine{h}\coloneqq |V(T)|$ and $\mathdefine{r}\coloneqq 500^{h-1}d$. Let $\mathdefine{\mathcal{D}}$ be a maximal $d$-packing in $G$ such that, for each $D\in \mathcal{D}$, $G[D]$ contains $T_h$ as a minor and has weak-radius at most $r$ in $G$. Hence, we may choose a set \define{$X_0$} of at most $|\mathcal{D}|$ vertices of $G$ such that $V(\bigcup\mathcal{D})\subseteq B_G(X_0, r)$. Since the packing outcome is assumed to fail and $T$ is a minor of $T_h$ by \cref{lem:bin-tree}, there exists $\mathdefine{\mu_0}<\kappa$ such that
\begin{equation}
\label{eq:size-of-X0}
|X_0|\leq |\mathcal{D}|\leq \mu_0.
\end{equation}

Let 
\[\textstyle \mathdefine{F}\coloneqq G-B_G(X_0,r+d).\]
Observe that if $F$ contains a subdivision $S$ of $T_h$ with weak-radius at most $r$ in $F$, then, since $S$ has weak-radius at most $r$ in $G$, $\mathcal{D}\cup \set{V(S)}$ contradicts the maximality of $\mathcal{D}$. Consequently, $F$ is $(h,r,\emptyset)$-clean. Since $h\geq 2$, we may apply \cref{thm:clean-yields-coarsifier} to obtain a $(d, r)$-coarsifier $\mathdefine{\mathscr{P}}$ of $F$.

Let $\mathdefine{\mathcal{A}}$ be the set of all $A\in \mathscr{P}$ such that $A\cap B_G(X_0,r+2d)=\emptyset$, and let 
\[\mathdefine{H}\coloneqq (F/\mathscr{P})[\mathcal{A}].\]
The following claim essentially says that $1$-packings in $H$ lift to $d$-packings in $G$.

\begin{claim}
\label{clm:lifting-packing}
For every $1$-packing $\mathcal{S}$ in $H$, we have that $(\bigcup S : S\in \mathcal{S})$ is a $d$-packing in $G$. Moreover, if $H[S]$ contains $T$ as a minor for some $S\in \mathcal{S}$, then $G[\bigcup S]$ contains $T$ as a minor.
\end{claim}

\begin{subproof}
Consider any pair $S_1,S_2\in \mathcal{S}$ that are disjoint and anti-complete in $H$. To prove the first part of the claim, it suffices to show that $\dist_G(\bigcup S_1, \bigcup S_2)>d$. Since $\mathscr{P}$ is a $(d,r)$-coarsifier of $F$, and $\bigcup S_1, \bigcup S_2$ are disjoint and anti-complete in $F$, we have $\dist_F(\bigcup S_1, \bigcup S_2)>d$. Therefore, if there is a $(\bigcup S_1, \bigcup S_2)$-path $P$ in $G$ of length at most $d$, then $P$ must exit $F$. Thus, $P$ intersects $B_G(X_0, r+d)$. Furthermore, since $P$ has an endpoint in $\bigcup S_1$ and $\len(P)\leq d$, $(\bigcup S_1)\cap B_G(X_0, r+2d)\not=\emptyset$. In particular, there exists $A\in S_1$, hence $A\in \mathcal{A}$, such that $A\cap B_G(X_0, r+2d)\not=\emptyset$, a contradiction. It follows that $\dist_G(\bigcup S_1, \bigcup S_2)>d$.

The second part of the claim follows from the following observation: since $S$ is a connected partition of $G[\bigcup S]$ such that contracting each part results in $H[S]$, $H[S]$ is a minor of $G[\bigcup S]$.
\end{subproof}

If $H$ has a $1$-packing of $\kappa$ minor-models of $T$, then by \cref{clm:lifting-packing}, it lifts to a $d$-packing in $G$ of $\kappa$ minor-models of $T$, a contradiction. Hence, $H$ does not have a $1$-packing of $\kappa$ minor-models of $T$. Therefore, \cref{lem:infinite-induced-DJMM} implies that there exist $\mathdefine{\mu_1}<\kappa$ and $Y_1\subseteq V(H)$ with $|Y_1|\leq |V(T)|\cdot \mu_1$ such that $\mathdefine{H'}\coloneqq H-B_H(Y_1,1)$ is $T$ minor-free. 

Since each part of $\mathscr{P}$ has weak-radius at most $r$ in $F$, there exists a set $\mathdefine{X_1}\subseteq V(F)$ of at most $|Y_1|$ vertices such that $\bigcup Y_1 \subseteq B_F(X_1, r)$. Hence, it follows that
\[\textstyle \bigcup B_H(Y_1,1) \subseteq B_F(X_1, 3r+1) \subseteq B_G(X_1, 3r+1),\]
and
\begin{equation}
\label{eq:size-of-X1}
|X_1| \leq |V(T)|\cdot \mu_1.
\end{equation}

Let 
\[\mathdefine{F^-}\coloneqq G-\big(B_G(X_0, 3r+2d)\cup B_G(X_1, 3r+1)\big).\]
Let \define{$\mathcal{Z}$} be the set of inclusion-minimal subsets $Z\subseteq V(F^-)$ such that $F^-[Z]$ contains $T$ as a minor. Since $T$ is finite and connected, each $Z\in \mathcal{Z}$ is finite and connected in $F^-$. For each $Z\in \mathcal{Z}$, define
\[\mathdefine{\Psi(Z)}\coloneqq \set{A\in \mathscr{P}:A\cap Z\not=\emptyset}.\]

\begin{claim}
\label{clm:Psi-finite-connected}
Each $\Psi(Z)$ is a finite and connected set of vertices of $H'$.
\end{claim}

\begin{subproof}
Firstly, since each $Z$ is finite, so is each $\Psi(Z)$. Next, we show that $\Psi(Z)$ is a connected set of vertices of $H'$. Recall that $Z\subseteq V(F^-)\subseteq V(F)$. Thus, $\Psi(Z)$ is the result of $Z$ after contracting each part of $\mathscr{P}$ in $F$. In particular, since $Z$ is connected in $F^-\subseteq F$ and connectedness is preserved under contraction, $\Psi(Z)$ is connected in $F/\mathscr{P}$. To complete the proof of the claim, it suffices to show that $\Psi(Z)\subseteq \mathcal{A}\setminus B_H(Y_1,1)$ since $H'=(F/\mathscr{P})[\mathcal{A}]-B_H(Y_1,1)$. Assume for a contradiction that $\Psi(Z)\not\subseteq \mathcal{A}\setminus B_H(Y_1,1)$. Then, there exists $A\in \mathscr{P}$ with $A\cap Z\not=\emptyset$ such that $A\not\in \mathcal{A}$ or $A\in B_H(Y_1, 1)$. In the former case, $A\cap B_G(X_0,r+2d)\not=\emptyset$ by definition of $\mathcal{A}$. Then, since $A$ has weak-radius at most $r$ in $F$ (hence in $G$), $A\subseteq B_G(X_0,3r+2d)$, so $Z\cap B_G(X_0,3r+2d)\not=\emptyset$, which contradicts $Z\subseteq V(F^-)$. In the latter case, $Z\cap (\bigcup B_H(Y_1,1))\supseteq Z\cap A \not=\emptyset$, thus $Z\cap B_G(X_1, 3r+1)\not=\emptyset$, which contradicts $Z\subseteq V(F^-)$. This proves that $\Psi(Z)\subseteq \mathcal{A}\setminus B_H(Y_1,1)$, as required.
\end{subproof}

Observe that, by \cref{clm:Psi-finite-connected}, the ball $B_{H'}(\Psi(Z),1)$ with $Z\in \mathcal{Z}$ is well-defined.

\begin{claim}
\label{clm:Z-packing}
If $(B_{H'}(\Psi(Z),1):Z\in \mathcal{Z})$ has $\kappa$ pairwise disjoint members, then $G$ has a $d$-packing of $\kappa$ minor-models of $T$.
\end{claim}

\begin{subproof}
Consider any pair $Z_1, Z_2\in \mathcal{Z}$ such that $B_{H'}(\Psi(Z_1),1)$ and $B_{H'}(\Psi(Z_2),1)$ are disjoint. It suffices to show that $\dist_G(Z_1,Z_2)>d$ and each $G[Z_i]$ contains $T$ as a minor. The second property already holds by definition of $\mathcal{Z}$, so we only show that $\dist_G(Z_1,Z_2)>d$. Since $H'$ is an induced subgraph of $H$, $(\Psi(Z_1),\Psi(Z_2))$ is a $1$-packing in $H$. Then, by the first part of \cref{clm:lifting-packing}, $(\bigcup \Psi(Z_1), \bigcup \Psi(Z_2))$ is a $d$-packing in $G$. Furthermore, since $Z_i\subseteq V(F^-)\subseteq V(F)$ and $\mathscr{P}$ is a partition of $F$, we have $Z_i \subseteq \bigcup \Psi(Z_i)$. It follows that $\dist_G(Z_1,Z_2)>d$, as required.
\end{subproof}

Recall that $H'$ is $T$ minor-free. Thus, by \cref{cor:nwow-forest}, $H'$ has a nice well-order-decomposition $\mathdefine{(W_t)_t}$ with bags of size at most $|V(T)|-1$.

For each $Z\in \mathcal{Z}$, let $\mathdefine{I_Z}$ be the set of bags that intersect $B_{H'}(\Psi(Z),1)$. Since each $\Psi(Z)$ is finite and connected in $H'$, \cref{lem:closed-intervals}\ref{item:closed-intervals:B(Z,1)} implies that $I_Z$ is a closed interval of bags. By \cref{lem:well-order-Helly}, either $(I_Z:Z\in \mathcal{Z})$ has $\kappa$ pairwise disjoint intervals, or there exists a set $\mathdefine{W}\subseteq (W_t)_t$ of at most $\mathdefine{\mu_2}<\kappa$ bags that hit every interval in $(I_Z:Z\in \mathcal{Z})$. In the former case, we find that $(B_{H'}(\Psi(Z),1):Z\in \mathcal{Z})$ has $\kappa$ pairwise disjoint members, and so \cref{clm:Z-packing} yields a forbidden packing. 
Hence the latter case holds. Then, $\mathdefine{Y_2}\coloneqq \bigcup W$ intersects every member of $(B_{H'}(\Psi(Z),1):Z\in \mathcal{Z})$, which implies that $B_{H'}(Y_2,1)$ intersects every member of $(\Psi(Z):Z\in \mathcal{Z})$.

Recall that each part of $\mathscr{P}$ has weak-radius at most $r$ in $F$, and $Y_2\subseteq V(H')\subseteq \mathscr{P}$. Hence, there exists a set $X_2\subseteq V(F)$ of at most $|Y_2|$ vertices such that $\bigcup Y_2\subseteq B_F(X_2, r)$. Moreover, $\bigcup B_{H'}(Y_2,1)\subseteq \bigcup B_H(Y_2,1)$ since $H'$ is an induced subgraph of $H$. Hence, it follows that
\begin{equation}
\label{eq:Y2-ball}
\textstyle \bigcup B_{H'}(Y_2,1)\subseteq \bigcup B_H(Y_2,1) \subseteq B_F(X_2,3r+1) \subseteq B_G(X_2,3r+1),
\end{equation}
and
\begin{equation}
\label{eq:size-of-X2}
|X_2| \leq (|V(T)|-1)\cdot \mu_2.
\end{equation}

Let $\mathdefine{X}\coloneqq X_0\cup X_1\cup X_2$ and let $\mathdefine{\mu}\coloneqq \max\set{\mu_0,\mu_1,\mu_2}<\kappa$. Then, \cref{eq:size-of-X0,eq:size-of-X1,eq:size-of-X2} imply that $|X|\leq \mu_0+|V(T)|\cdot \mu_1 + (|V(T)|-1)\cdot \mu_2 \leq \mu+|V(T)|\cdot \mu + (|V(T)|-1)\cdot \mu$. Since $|V(T)|$ is finite, if $\mu$ is infinite, then $|X|\leq \mu$. On the other hand, if $\mu$ is finite, then $|X|\leq \mu+|V(T)|\cdot \mu + (|V(T)|-1)\cdot \mu = 2|V(T)|\cdot \mu$. In either case,
\begin{equation}
\label{eq:size-of-X}
|X| \leq 2|V(T)|\cdot \mu.
\end{equation}

\begin{claim}\label{clm:final-main}
$G-B_G(X,3r+2d)$ is $T$ minor-free.
\end{claim}

\begin{subproof}
Consider any inclusion-minimal set $Z\subseteq V(G)$ such that $G[Z]$ contains $T$ as a minor. We show that $Z\cap B_G(X,3r+2d)\not=\emptyset$. If $Z\cap B_G(X_0\cup X_1, 3r+2d)\not=\emptyset$, then we are done. Hence, we may assume that $Z$ is disjoint from $B_G(X_0\cup X_1, 3r+2d)$. Then $Z$ is disjoint from $B_G(X_0, 3r+2d)\cup B_G(X_1, 3r+1)$, which implies that $G[Z]\subseteq F^-$. It follows that $Z\in \mathcal{Z}$. Since $B_{H'}(Y_2, 1)$ intersects every member of $(\Psi(Z'):Z'\in \mathcal{Z})$, there exists $A\in \Psi(Z)\cap B_{H'}(Y_2, 1)$. By definition of $\Psi(Z)$, $A\cap Z\not=\emptyset$ and, by \cref{eq:Y2-ball}, $A\subseteq B_G(X_2, 3r+1)$. Hence, $Z\cap B_G(X_2, 3r+1)\not=\emptyset$, so $Z\cap B_G(X,3r+2d)\not=\emptyset$, as required.
\end{subproof}

Finally, $3r+2d=3\cdot 500^{h-1}d+2d\leq 500^{|V(T)|}d$, \cref{clm:final-main}, and \cref{eq:size-of-X} imply that the theorem holds.
\end{proof}

\begin{theorem}
\label{thm:far-apart-forests}
For each forest $F$, there exist functions $f,g:\mathbb{N}\rightarrow \mathbb{N}$ such that, for all $k,d\in \mathbb{N}$ and for every graph $G$, either $G$ has $k$ minor-models of $F$ that are pairwise at distance greater than $d$, or there exists $X\subseteq V(G)$ with $|X|\leq f(k)$ such that $G-B_G(X,g(d))$ is $F$ minor-free.
Moreover, this holds with $f(k)\in \mathcal{O}_F(k)$ and $g(d)\in \mathcal{O}_F(d)$.
\end{theorem}

\begin{proof}
Suppose $F$ is a forest with $m$ components. Let $T$ be a tree that contains $F$ as a spanning subgraph, and let $f_T$ and $g_T$ be given by \cref{thm:main-intro} when applied to $T$. Then $g_T(d)=cd$ for some $c>0$ depending only on $F$. Now, consider any graph $G$ that does not contain $k$ minor-models of $F$ that are pairwise at distance greater than $d$. Since $F\subseteq T$, there exists $X\subseteq V(G)$ with $|X|\leq f_T(k)=2|V(T)|(k-1)$ such that $G'\coloneqq G-B_G(X,cd)$ is $T$ minor-free. It follows from the Pathwidth Theorem of \citet{BIENSTOCK1991274} that $G'$ has a path-decomposition $\mathcal{W}$ with bags of size at most $|V(T)|-1=|V(F)|-1$. Let $\mathcal{F}$ be the set of all $F$ minor-models in $G'$ that are disjoint from $B_G(X,(c+1)d)$. Observe that, for each $M\in \mathcal{F}$, $B_{G'}(\bigcup M, d)=B_G(\bigcup M, d)$. Moreover, for each $M\in \mathcal{F}$, the set $A_M$ of bags that intersect $B_G(\bigcup M,d)$ is a union of at most $m$ intervals in $\mathcal{W}$. If $\set{A_M:M\in \mathcal{F}}$ has $k$ disjoint members, then we find a forbidden packing of $F$ minor-models in $G$. Hence, a theorem of \citet{Kaiserintervals} implies that a set of at most $(m^2-m+1)(k-1)$ bags hit each $B_G(\bigcup M,d)$. Then, by letting $X'$ be the union of these bags along with $X$, we find that $G-B_G(X',(c+1)d)$ is $F$ minor-free, and $|X'|\leq 2|V(F)|(k-1)+(|V(F)|-1)(m^2-m+1)(k-1)$, which is in $\mathcal{O}_F(k)$.
\end{proof}

\vspace{-0.5cm}

\paragraph{Acknowledgements:}
The author is very grateful to David Wood and Neel Kaul for fruitful discussions throughout the research and for their feedback on the manuscript.

\vspace{-0.5cm}

\paragraph{AI Declaration:}
The author found the proof by hand. AI was only used to calculate bounds on $s_2$ and $R_2$ in \cref{thm:clean-yields-coarsifier} and to draw the figures. Prior to submission, AI reviewed the paper for mathematical and grammatical correctness. The author corrected the minor issues flagged.

\vspace{-0.5cm}

\setlength{\bibsep}{0.1ex}

\end{document}